\documentclass[11pt]{amsart}

\usepackage[a4paper,margin=1.05in]{geometry}
\newcommand{\stl}{\setlength\abovedisplayskip{3pt}	\setlength\belowdisplayskip{3pt}}

\usepackage{fancyhdr}
\allowdisplaybreaks

\usepackage{graphicx}
\usepackage{epstopdf}
\usepackage[caption=false]{subfig}
\usepackage{algorithmic}
\usepackage{stmaryrd}
\usepackage[normalem]{ulem}

\ifpdf
  \DeclareGraphicsExtensions{.eps,.pdf,.png,.jpg}
\else
  \DeclareGraphicsExtensions{.eps}
\fi

\usepackage{amsmath,amssymb,amsthm,amsfonts,tikz,mathtools}
\newtheorem{theorem}{Theorem}[section]
\newtheorem{lemma}{Lemma}[section]

\newtheorem{remark}{Remark}[section]
\newtheorem{example}{Example}

\newcommand{\la}{\lambda}
\newcommand{\ga}{\gamma}
\newcommand{\ls}{\lesssim}

\newcommand{\pa}{\partial}
\newcommand{\Om}{\Omega}

\newcommand{\He}{H_{0,{\rm even}}}
\newcommand{\loc}{\mathrm{loc}}

\newcommand{\T}{{\mathcal{T}}}
\newcommand{\E}{{\mathcal{E}}}

\newcommand{\N}{{\mathcal{N}}}
\newcommand{\X}{{\mathcal{X}}}

\newcommand{\D}{{\mathcal{D}}}
\newcommand{\OO}{{\mathcal{O}}}
\newcommand{\F}{{\mathcal{F}}}

\newcommand{\rmd}{{\mathrm{d}}}
\newcommand{\bfi}{\mathbf{i}}

\newcommand{\norm}[1]{\left\Vert#1\right\Vert}
\newcommand{\abs}[1]{\left\vert#1\right\vert}
\newcommand{\norme}[1]{\interleave #1\interleave}
\newcommand{\eq}[1]{\begin{align}#1\end{align}}
\newcommand{\eqn}[1]{\begin{align*}#1\end{align*}}

\numberwithin{theorem}{section}
\numberwithin{equation}{section}
\numberwithin{figure}{section}

\usepackage{mathrsfs}
\usepackage{bm}
\usepackage{enumerate}

\usepackage{color}
\usepackage{xcolor}
\colorlet{inlinkcolor}{green!50!black}
\colorlet{exlinkcolor}{red!50!black}
\usepackage[colorlinks = true,
  allcolors = inlinkcolor,
  urlcolor = exlinkcolor,
            ]{hyperref}
            
\usepackage{indentfirst}

\title{Enhancing Eigenvalue Approximation by Continuous Interior Penalty Finite Element Method}
\author{Yuhang Zi}
\address[A1]{Department of Mathematics, Nanjing University, Jiangsu,
	210093, P.R. China}
\email{652022210019@smail.nju.edu.cn}
\author{Haijun Wu}
\address[A2]{Department of Mathematics, Nanjing University, Jiangsu,
	210093, P.R. China}
\email{hjw@nju.edu.cn}

\begin{document}
\maketitle

\begin{abstract}
	We analyze a continuous interior penalty finite element method (CIP-FEM) for the Laplace eigenvalue problem and establish optimal order error estimates for general penalty parameters. For Cartesian meshes, an explicit formula of the penalty parameter for the CIP-FEM  of any order is given to enhance the eigenvalue approximation, yielding a two-order improvement in the convergence rate compared with the standard FEM of the same order. Numerical tests illustrate the error estimates for eigenvalues and demonstrate the improved convergence order of the CIP-FEM.
	
	\smallskip
	\noindent\textbf{Keywords}: CIP-FEM, Laplace eigenvalue problem, general error estimates, eigenvalue approximation enhancement, penalty parameter
\end{abstract}

\section{Introduction}
Eigenvalue problems play a fundamental role in scientific computing, with applications in vibration analysis and electromagnetic resonance \cite{application1,application2}. In particular, Laplace eigenvalues characterize vibration frequencies and diffusion rates and reveal important geometric properties of the underlying domain \cite{laplaceApplication2,laplaceApplication5,laplaceApplication1}. In this paper, we consider the following Laplace eigenvalue problem:
\begin{equation}\label{laplace}
	-\Delta u=\lambda u \quad\text{in }\Omega,
	\qquad u=0 \quad\text{on }\Gamma:=\partial\Omega,
\end{equation}
where $\Omega\subset\mathbb{R}^d$ ($d = 1, 2, 3$) is a bounded Lipschitz polyhedral domain. 

The abstract spectral approximation theory of Babu\v{s}ka and Osborn provides a general framework for the convergence analysis of finite element discretizations of elliptic eigenvalue problems \cite{babuska1991,boffi2010}. Under suitable regularity and mesh assumptions, the standard conforming finite element method (FEM) with polynomial degree $p$ yields eigenvalue errors of order $\mathcal{O}(h^{2p})$, where $h$ denotes the mesh size \cite{Ern2021}. Optimal order eigenvalue convergence has also been established for nonconforming finite element methods \cite{nonconforming}, discontinuous Galerkin methods \cite{DG}, weak Galerkin methods \cite{WG}, and mixed finite element methods \cite{mixedFEM1}. In particular, certain hybridizable discontinuous Galerkin methods achieve a higher eigenvalue convergence rate of $\mathcal{O}(h^{2p+1})$ \cite{HDG}.

Our research is based on the continuous interior penalty finite element method (CIP-FEM), which was first proposed by Douglas and Dupont \cite{Douglas} in the 1970s to solve elliptic and parabolic problems. It uses the same approximation space as that of the FEM but modifies its bilinear form by adding a least squares term penalizing the jump of the normal derivative of the discrete solution at interior mesh interfaces (i.e., common nodes, edges, and faces for $d=1,2,$ and $3$, respectively), which was also recognized as a stabilization technique \cite{Burman2007Continuous}. The CIP-FEM has been extended by adding more penalty terms on jumps of higher normal derivatives and applied to Helmholtz equations with large wavenumbers, demonstrating great ability in reducing phase errors as well as pollution errors inherent in the classical FEM \cite{cip2,cip3,ciplw,dispersion}.  In particular, \cite{dispersion} finds an explicit formula of the penalty parameter for the CIP-FEM on Cartesian meshes, with which the phase error can be reduced by two orders in $h$ for any $p$. Recently, CIP-FEM has been applied to eigenvalue problems and shown potential to improve the accuracy of eigenvalue approximations by tuning the penalty parameters.   In \cite{SoftFEM2021}, the CIP-FEM (also termed SoftFEM) was applied  to solve elliptic eigenvalue problems and achieved a quartic convergence rate for the linear CIP-FEM on  one-dimensional equidistant meshes when its softness parameter (i.e., the negative of the penalty parameter) is chosen to be $1/12$. Moreover, in \cite{GeneralizedSoftFEM2025}, the SoftFEM was extended  by introducing an additional penalty term into the mass bilinear form, achieving sixth- and eighth-order eigenvalue convergence for the linear version in the  one-dimensional case. In \cite{SoftIGA2023}, the idea of SoftFEM was extended to isogeometric analysis (IGA) to solve elliptic eigenvalue problems using the B-spline discrete space. With a suitable choice of the softness parameter, the SoftIGA achieves an eigenvalue convergence rate of $\mathcal{O}(h^{2p+2})$ for $p=2,3,4,5$ on one-dimensional equidistant meshes.  We would like to mention that various postprocessing techniques have been developed to enhance eigenvalue approximations, including Richardson extrapolation \cite{Richardson-extrapolation} and polynomial preserving recovery \cite{ppr,pprwz}.

The purpose of this paper is twofold. First, we analyze a slightly modified  CIP-FEM of $p$-th order for the Laplace eigenvalue problem \eqref{laplace}. Compared with the CIP-FEM proposed in \cite{cip3}, we add penalty terms not only at interior mesh interfaces (see \eqref{eJ1}) as in \cite{cip3} but also at boundary of the domain (see \eqref{eJ2}). Such a modification is useful for improving the accuracy of the CIP-FEM with even order $p$ for \eqref{laplace} with the Dirichlet boundary condition. Using the abstract spectral approximation theory of Babu\v{s}ka and Osborn \cite{babuska1991} together with additional efforts to estimate the penalty terms, we  establish the optimal-order error estimate $\frac{\abs{\la-\la_{h}}}{\la}\lesssim \la_{h}C_{\la}^2h^{2p}$ for the CIP-FEM with general penalty parameters (see Theorem~\ref{thm:CIP-FEM error estimates}), where $\la$ is the exact eigenvalue, $\la_h$ is its CIP-FE approximation, $h$ is the mesh size, and $C_\la$ depends on the $H^{p+1}$ norm of the eigenfunction. This estimate is of the same order as that of the FEM of order $p$.

 Second, we aim to improve the accuracy of the CIP-FE eigenvalues by tuning the penalty parameters.  Motivated by the ``dispersion'' analysis of the CIP-FEM for the Helmholtz equation \cite{dispersion}, we initially consider the $p$-th order CIP-FEM with only penalty terms on the jumps of $p$-th normal derivatives across interior mesh interfaces. By choosing an appropriate penalty parameter $\ga$,  the accuracy of discrete eigenvalues can be improved by two orders in $h$ for odd $p$, but not for even $p$. To remedy this, we also add  penalty terms on $p$-th normal derivatives at the boundary $\Gamma$, with penalty parameter $2\ga$. Specifically, we first consider the one-dimensional problem on equidistant meshes and establish the following error estimate for  the $p$-th order CIP-FEM:
\stl\begin{align*}
	\frac{\la_h-\la}{\la}
	=\Big(
	\frac{1}{2p+1}\left[\frac{p!}{(2p)!}\right]^2+\gamma
	\Big)\lambda^{p}h^{2p}
	+\mathcal{O}(\lambda^{p+1}h^{2p+2}).
\end{align*}
Therefore, choosing the penalty parameter $\ga=-\frac{1}{2p+1}\big[\frac{p!}{(2p)!}\big]^2$ in the CIP-FEM enhances the eigenvalue approximation by two orders in $h$, from $\mathcal{O}(h^{2p})$ to $\mathcal{O}(h^{2p+2})$.   The key idea is to identify the CIP-FE eigenvalue $\la_h$ as an eigenvalue of an auxiliary local generalized matrix eigenvalue problem of size $p$, obtained by expressing the CIP-FE eigenvector  as a combination of the real and imaginary parts of a Bloch-wave vector (see Theorem~\ref{thm:local=global}).  Then we follow the dispersion techniques in \cite{dispersion} to analyze the local eigenvalue problem of size $p$ and obtain the desired error estimate for the global CIP-FE eigenvalue (see Theorem~\ref{main}). The analysis is then extended to two dimensions through the tensor-product structure of the discrete matrices, which expresses the two-dimensional eigenvalues as sums of their one-dimensional counterparts and the corresponding eigenvectors as tensor products. An analogous extension to three dimensions is briefly discussed.

The remainder of the paper is organized as follows. In Section~\ref{section2}, we introduce the mesh assumptions and the CIP-FEM. In Section~\ref{section3}, we establish optimal order error estimates for the CIP-FEM with general penalty parameters. In Section~\ref{section4}, we present the explicit formula for the penalty parameter of the CIP-FEM in the one-dimensional case, that can enhance the eigenvalue approximation by two orders, from $\mathcal{O}(h^{2p})$ for the FEM of any order $p$ to $\mathcal{O}(h^{2p+2})$.    In Section~\ref{section5}, we extend the superconvergence  result to two- and three-dimensional cases on Cartesian meshes. Finally, some numerical results are given in Section~\ref{section6} to illustrate the theoretical findings.

Throughout this paper, we use notations $A \ls B$ and $A \gtrsim B$ for the inequalities $A \leq CB$ and $A \geq CB$, respectively, where $C$ is a positive number independent of the mesh size $h$, but the value of which may vary in different instances. The shorthand notation $A \eqsim B$ represents $A \leq CB$ and $B \leq CA$ hold simultaneously.

\section{Laplace Eigenvalue Problem and CIP-FEM}\label{section2}
In this section, we formulate the Laplace eigenvalue problem and the CIP-FEM. We first introduce some notation. For a domain $D \subset  \mathbb R^d$ ($d=1,2,3$) and $s \in \mathbb R$, we shall use the standard  Sobolev spaces $L^{\infty}(D)$, $L^2(D)$, and $ H^s(D)$ \cite{adams}. We denote $\norm{\cdot}_{L^{\infty}(D)}$, $\norm{\cdot}_{D}$, $\norm{\cdot}_{s,D}$, and $\abs{\cdot}_{s,D}$ as the standard $L^{\infty}$-norm, $L^2$-norm, $H^s$-norm, and $H^s$-seminorm, respectively. In particular, $(\cdot,\cdot)_D$ and $\left<\cdot,\cdot\right>_{\Sigma}$ for $\Sigma \subset \partial D$ denote the $L^2$-inner product on $L^2(D)$ and $L^2(\Sigma)$ spaces, respectively. For simplicity, denote
\begin{align*}
	&\norm{\cdot}:=\norm{\cdot}_{\Omega}, \; \norm{\cdot}_s:=\norm{\cdot}_{s,\Omega}, \; \abs{\cdot}_s:=\abs{\cdot}_{s,\Omega}, 
	\;(\cdot,\cdot):=(\cdot,\cdot)_{\Omega}, \; \text{and} \; \left<\cdot,\cdot\right>:=\left<\cdot,\cdot\right>_{\partial \Omega}.
\end{align*}

\subsection{Problem Statement}
We start from the Laplace eigenvalue problem \eqref{laplace} with homogeneous Dirichlet boundary condition.
Taking the $L^2$-inner product of \eqref{laplace} with a test function $v \in C_0^\infty(\Omega)$, integrating over $\Omega$, and applying Green's formula, we arrive at the following variational formulation: find $(\la,u)\in \mathbb{R}\times H_0^1(\Omega)$ with $\norm{u}=1$, such that
\begin{equation}\label{VP}
	a(u,v)=\la (u,v) \quad \forall v \in H_0^1(\Omega),
\end{equation}
where $a(u,v) := (\nabla u, \nabla v)$. The eigenvalue problem \eqref{laplace} has a countable sequence of eigenvalues \cite{boffi2010}:
\begin{equation*}
	0<\la_1\le\la_2\le\la_3\le\ldots\nearrow+\infty,
\end{equation*}
and corresponding eigenvectors:
\begin{equation*}
	u_1,u_2,u_3,\ldots,
\end{equation*}
form an orthonormal basis of $L^2(\Omega)$ and satisfy 
\begin{equation*}
	a(u_i,u_j)=\la_i (u_i,u_j)=\la_i\delta_{ij}, \quad i,j=1,2,3,\ldots,
\end{equation*}
where $\delta_{ij}$ denotes the Kronecker delta.

\subsection{CIP-FEM}
Let $\mathcal{T}_h$ be a conforming partition of $\overline{\Omega}$ into intervals for $d=1$, quadrilateral elements for $d=2$, and hexahedral elements  for $d=3$. Here, conforming means that, for any two distinct elements $K,K' \in \mathcal{T}_h$, the intersection $\overline{K}\cap\overline{K'}$ is either empty or a common vertex, edge, or face of both elements. For each $K\in\mathcal T_h$, we define $h_K := \operatorname{diam}(K)$. Similarly, for each edge/face $e$ of $K\in\mathcal T_h$, define $h_e := \operatorname{diam}(e)$. Let $h:=\max_{K\in\mathcal T_h} h_K$. Let the reference element be
$$
\widehat K := (0,1)^d .
$$
We also assume that the mesh is regular in the following sense (cf. \cite[Assumption 10.1]{spence}): for every $K\in\mathcal T_h$, there exists an invertible multilinear map $F_K:\widehat K\mapsto K$ satisfying
\eq{\label{G-R regular} h_K^{-|\alpha|}\norm{ \D^{\alpha}F_K }_{L^\infty(\hat K)}+h_K\norm{(\D F_K )^{-1}}_{L^\infty(\hat K)}\ls 1,\quad |\alpha|\ge 1,\;\alpha_i\le 1,}
where $\D F_K $ is the Jacobian matrix of $F_K$, $\alpha =(\alpha_1,\ldots,\alpha_d) \in \N^d$ is a multi-index with length $\abs{\alpha} = \sum_{i=1}^d \alpha_i$. For simplicity, introduce the broken Sobolev space $H^s(\T_h):=\big\{v:\; v|_K\in H^s(K)\;\forall K\in\T_h\big\}$ with the norm $\norm{v}_{s,\T_h}:=\big(\sum_{K\in\T_h}\norm{v}_{s,K}^2\big)^{\frac 12}$.


\begin{remark}
	Our general error estimates in the subsequent section can be generalized to more general quadrilateral meshes \cite{Qk1971, ming2002quadrilateral, W1p2017}. For the ease of presentation,  we provide a unified analysis  for both $d=2$ and $d=3$ under the assumption~\eqref{G-R regular}. 
\end{remark}

The set of all $(d-1)$-faces of $\mathcal{T}_h$ is denoted by $\mathcal{E}_h$ and the set of all interior and boundary $(d-1)$-faces by $\mathcal{E}_h^I$ and $\mathcal{E}_h^B$, respectively. Let
\begin{align*}
	\mathbb{Q}_{p} &:= \text{the space of polynomials of degree at most } p \text{ in each variable}, \\
	V_h &:= \Big\{ v_h \in H_0^1(\Omega): \; \left( v_h \mid_K \right) \circ F_K \in \mathbb{Q}_p(\widehat K)\; \forall K \in \mathcal{T}_h \Big\}, \\
	\mathcal{N}_{h} &:= \text{the set of all global nodes of the finite element space } V_{h}, \\
	\Phi\;&:=\Big\{\phi_{\bm{x}}\in V_h:\; \phi_{\bm{x}}(\bm{x})=1,\; \phi_{\bm{x}}(\bm{x'})=0\; \forall  \bm{x}\neq\bm{x}'\in \N_h \Big\}.
\end{align*}

To formulate the CIP-FEM, we define the jump  of $v$ across a $(d-1)$-face $e$ as 
	\begin{align*}
		[v]|_e:=\begin{cases}
			v|_{K_1}-v|_{K_2}, &e=\pa K_1\cap\pa K_2\in\E_h^I,\\
			v,&e\in\E_h^B.
		\end{cases}
	\end{align*}
	Without loss of generality, set $\mathbf{n}_e=\mathbf{n}_{K_1}=-\mathbf{n}_{K_2}$, where $\mathbf{n}_{K_i}$ denote the unit outward normal to $\partial K_i$, $i=1,2$. We introduce the following penalty terms on the interior and boundary $(d-1)$-faces, respectively:
\begin{align}
	J_1(u,v) &:= \sum_{j=1}^p \sum_{e\in\E_h^I} \ga_{j,e}^1 h_e^{2j-1} \left<\left[\frac{\partial^j u}{\partial\mathbf{n}_e^j}\right], \left[\frac{\partial^j v}{\partial\mathbf{n}_e^j}\right]\right>_e,\label{eJ1}\\
	J_2(u,v) &:= \sum_{\substack{j=2 \\ j \text{ even}}}^p \sum_{e\in\E_h^B} \ga_{j,e}^2 h_e^{2j-1} \left<\frac{\partial^{j} u}{\partial \mathbf{n}_e^{j}}, \frac{\partial^{j} v}{\partial \mathbf{n}_e^{j}}\right>_e \quad \forall u,~v \in V, \label{eJ2}
\end{align}
where $V:=H_0^1(\Omega)\cap H^{p+1}(\T_h)$ and $\ga_{j,e}^1$ and $\ga_{j,e}^2$ are penalty parameters to be specified later. Let $\He^s(\Om):=\{v\in H^s(\Om):\; \frac{\partial^{j} v}{\partial \mathbf{n}^{j}}=0 \text{ on }\Gamma, \;0\le j~\text{even} \le s-1\}$. It is clear that if $(\lambda, u)$ is an exact eigenpair of \eqref{laplace} and $u\in H^{p+1}$, then $u\in \He^{p+1}(\Omega)$ and $J_1(u,v)=J_2(u,v)=0$. Introduce the following bilinear form $a_h$ by adding the above penalty terms to the bilinear form $a$ from the original eigenvalue problem, i.e.,
\begin{equation}\label{eq:a_h}
	a_h(u,v):=a(u,v)+J_1(u,v)+J_2(u,v).
\end{equation}
Clearly,  the exact eigenpair satisfies:  
\begin{equation}\label{VP-ah}
	a_h(u,v)=\la (u,v)\quad\forall v\in V.
\end{equation}
Then the CIP-FEM reads as follows: find $(\la_h,u_h)\in \mathbb{R}\times V_h$ with $\norm{u_h}=1$, such that
\begin{equation}\label{VP-CIP}
	a_h(u_h,v_h)=\la_h (u_h,v_h)\quad\forall v_h\in V_h.
\end{equation}

\begin{remark}
	{\rm (a)} If $\ga_{j,e}^1=\ga_{j,e}^2 \equiv 0$, then the CIP-FEM becomes the standard FEM. 
	
	{\rm (b)} CIP-FEM was first proposed by Douglas and Dupont \cite{Douglas} in the 1970s for elliptic and parabolic problems, and was generalized to solving Helmholtz equation with large wave number \cite{cip3,cip2,dispersion}. Compared with the CIP-FEM proposed in \cite{cip3}, our CIP-FEM additionally imposes boundary penalty terms on even-order normal derivatives, which helps improve eigenvalue approximations by CIP-FEM of even order $p$. Specifically, when $p=2$,
	$
		J_2(u,v) = 
			\sum_{e\in\E_h^B} \ga_{2,e}^2 h_e^{3} \left<\frac{\partial^{2} u}{\partial \mathbf{n}_e^{2}}, \frac{\partial^{2} v}{\partial \mathbf{n}_e^{2}}\right>_e.
	$ 
	The boundary penalty terms in $J_2$ should be adapted to ``odd"-order normal derivatives if the Neumann boundary condition $\frac{\partial u}{\partial n}=0$ is considered.
	
	{\rm (c)} The SoftFEM introduced in \cite{SoftFEM2021} is a special case of the CIP-FEM, where only the jumps of the first-order normal derivatives are penalized, and with nonpositive penalty parameters; that is, $\ga_{1,e}^1\le 0$, $\ga_{j,e}^1\equiv 0$ for $j\ge 2$ and $\ga_{j,e}^2\equiv 0$ for even $j\ge 2$. We also note that such an improvement was established in \cite{SoftFEM2021}  only for one-dimensional linear elements, and in \cite{SoftIGA2023} for B-spline elements of orders $p=2,3,4,5$, by introducing additional boundary penalty terms on the $p$-th normal derivatives for even $p$.
\end{remark}

Let $N:=\mathrm{dim}V_h$. Under certain conditions on the penalty parameters (see Lemma~\ref{lem:a_h} below), the CIP-FEM has a sequence of discrete eigenvalues:
\stl\begin{equation*}
	\la_{1,h}\le\la_{2,h}\le\ldots\le\la_{N,h},
\end{equation*}
and corresponding eigenfunctions:
\begin{equation*}
	u_{1,h},u_{2,h},\ldots,u_{N,h},
\end{equation*}
 satisfy
\begin{equation*}
	a_h(u_{i,h},u_{j,h})=\la_{i,h} (u_{i,h},u_{j,h})=\la_{i,h}\delta_{ij}, \quad i,j=1,2,\ldots,N.
\end{equation*}

 We also need the following energy norm on the space V:
\begin{equation}\label{norme}
	\begin{split}
		\norme{v}_{\ga}:=\bigg( \norm{\nabla v}^2  & + \sum_{j=1}^p \sum_{e\in\E_h^I} \abs{\ga_{j,e}^1} h_e^{2j-1} \norm{\left[\frac{\partial^j v}{\partial\mathbf{n}_e^j}\right]}_e^2  + \sum_{\substack{j=2 \\ j \text{ even}}}^p \sum_{e\in\E_h^B} \abs{\ga_{j,e}^2} h_e^{2j-1} \norm{\frac{\partial^{j} v}{\partial \mathbf{n}_e^{j}}}_e^2 \bigg)^{\frac 1 2}.
	\end{split}
\end{equation}
Noting that the exact solution may not be in V , we introduce the following function to measure the error of a discrete approximation \cite{cip3}: for any $v\in H^1(\Omega),~v_h\in V_h$,
\begin{equation}\label{E}
	\begin{split}
		E_{\ga}(v,v_h):=\bigg( \norm{\nabla (v-v_h)}^2  & + \sum_{j=1}^p \sum_{e\in\E_h^I} \abs{\ga_{j,e}^1} h_e^{2j-1} \norm{\left[\frac{\partial^j v_h}{\partial\mathbf{n}_e^j}\right]}_e^2  \\
		&+ \sum_{\substack{j=2 \\ j \text{ even}}}^p \sum_{e\in\E_h^B} \abs{\ga_{j,e}^2} h_e^{2j-1} \norm{\frac{\partial^{j} v_h}{\partial \mathbf{n}_e^{j}}}_e^2 \bigg)^{\frac 1 2}.
	\end{split}
\end{equation}
Clearly, $E_{\ga}(v,v_h)=\norme{v-v_h}_{\ga}$ if $v_h\in V_h$ and $v\in \He^{p+1}(\Omega)$.

\section{General Error Estimates}\label{section3}
 In this section, following the abstract framework of \cite{babuska1991}, we reformulate both of these problems as an operator equation and establish optimal-order error estimates for the CIP-FEM with general penalty parameters on meshes described in Section~\ref{section2}. Note that this section ignores the effect of the penalty parameters, and therefore does not lead to an improvement in the eigenvalue convergence rate compared to FEM of the same order.

\subsection{Preliminaries}
We first rewrite the Laplace eigenvalue problem \eqref{VP} as an operator equation. We define the operator $T:L^2(\Omega)\rightarrow H_0^1(\Omega)$ as follows: for given $u \in L^2(\Omega)$, $Tu \in H_0^1(\Omega)$ satisfies
\begin{equation}\label{T}
	a(Tu,v)=(u,v)\quad \forall v \in H_0^1(\Omega).
\end{equation}
The bilinear form $a(u,v)$ is bounded and coercive on $H_0^1(\Omega)$ \cite{sun2016finite}, hence by the Lax-Milgram lemma $T$ is well defined. It is clear that $T$ is selfadjoint. Using the operator $T$ we can rewrite  \eqref{VP} as the problem of finding $(\la,u)\in \mathbb{R}\times H_0^1(\Omega)$ with $\norm{u}=1$, such that
\begin{equation}\label{operator equation T}
	\la Tu=u.
\end{equation}
Thus, $(\la,u)$ is an eigenpair of \eqref{VP} if and only if $(\la^{-1}, u)$ is an eigenpair of $T$.

The following lemma establishes the boundedness and coercivity of the bilinear form $a_h(\cdot,\cdot)$.
\begin{lemma}\label{lem:a_h}
	There exist constants $\ga_1,~\ga_2>0$ such that if $-\ga_1 \leq \ga_{j,e}^1 \lesssim 1$ $(e\in \E_h^I, 1\le j\le p)$ and $-\ga_2 \leq \ga_{j,e}^2 \lesssim 1$ $(e\in \E_h^B, 2\le j \text{ even}\le p)$, then
	\begin{align}
		\abs{a_h(u,v)}&\lesssim\norme{u}_{\ga}\norme{v}_{\ga} \quad \forall u,~v \in V, \label{boundedness}\\
		a_h(v_h,v_h)&\gtrsim\norme{v_h}_{\ga}^2 \quad \forall v_h \in V_h. \label{coercivity}
	\end{align}
\end{lemma}
\begin{proof}
	Since the proof of \eqref{boundedness} is straightforward by using the Cauchy-Schwarz inequality, we only prove \eqref{coercivity}. From the local trace inequality on each element and the inverse inequality, we have
	\begin{align*}
		\sum_{e\in\E_h^I\cup\E_h^B}h_e^{2j-1} \norm{\left[\frac{\partial^j v_h}{\partial \mathbf{n}_e^j}\right]}_e^2&\lesssim\sum_{K\in\T_h}h_K^{2j-1}\abs{v_h}_{j,\partial K}^2\lesssim\sum_{K\in\T_h}h_K^{2j-1}h_K^{-1}\abs{v_h}_{j,K}^2\lesssim \norm{\nabla v_h}^2.
	\end{align*}
	Therefore, we have 
	$\norme{v_h}_{\ga}\ls \norm{\nabla v_h},$ and 
	$
		J_1(v_h,v_h)+J_2(v_h,v_h)\gtrsim  -(\ga_1+\ga_2)\norm{\nabla v_h}^2,
	$ for any $v_h\in V_h$.
	Thus, by taking $\ga_1+\ga_2$ to be sufficiently small, we conclude that
	\begin{equation*}
		a_h(v_h,v_h)\ge\frac{1}{2}\norm{\nabla v_h}^2\eqsim\norme{v_h}_{\ga}^2.
	\end{equation*}
	This completes the proof of the lemma.
\end{proof}


Now we can rewrite \eqref{VP-CIP} as a discrete operator equation. We define the operator $T_h:L^2(\Omega)\rightarrow V_h$ as follows: for given $u \in L^2(\Omega)$, $T_hu \in V_h$ satisfies
\begin{equation}\label{T_h}
	a_h(T_hu,v)=(u,v)\quad \forall v \in V_h.
\end{equation}
It is clear that $T_h$ is well defined under the conditions of Lemma~\ref{lem:a_h}. Then we can rewrite  \eqref{VP-CIP} as the problem of finding $(\la_h,u_h)\in \mathbb{R}\times V_h$ with $\norm{u_h}=1$, such that
\begin{equation}\label{operator equation T_h}
	\la_h T_hu_h=u_h.
\end{equation}
Similarly, $(\la_h,u_h)$ is an eigenpair of \eqref{VP-CIP} if and only if $(\la_h^{-1}, u_h)$ is an eigenpair of $T_h$.

%

The following lemma gives an approximation result of the FE space.
\begin{lemma}\label{lem:appro E}
	Let $s\in\{1,2,\cdots,p+1\}\cup\{3/2\}$. Suppose $|\ga_{j,e}^1|\ls 1$ $(e\in\E_h^I, 1\leq j\leq p)$ and $|\ga_{j,e}^2|\ls 1$ $(e\in\E_h^B, 1\leq j~\text{even}\leq p)$. Then, for any $u \in \He^s(\Omega)$,
	there exists $\hat{u}_h \in V_h$ such that
	\begin{align}\label{eq:appro E}
		\norm{u-\hat{u}_h}+h E_\ga(u,\hat{u}_h)&\lesssim  h^s\norm{u}_s.
	\end{align}
\end{lemma}
\begin{proof} We only consider the case where $s$ is an integer, as the case $s=3/2$ follows by space interpolation theory \cite{brenner2008mathematical}.
Let $\hat{u}_h$ be the standard Lagrange interpolant if $s\ge 2$, and the Scott-Zhang interpolant otherwise  (cf. \cite{brenner2008mathematical}). From the scaling argument, the Bramble-Hilbert lemma \cite{Qk1971,Ern2021}, and \eqref{G-R regular}, we have the following error estimates (proofs omitted):
	\begin{align}\label{eq:appro}
		\norm{u-\hat{u}_h}_{j,\T_h}&\lesssim  h^{s-j}\norm{u}_s,\quad 0\le j\le s.
	\end{align}

It remains to prove the estimate for $E_\ga(u,\hat u_h)$. We first estimate penalty terms in $E_\ga(u,\hat u_h)$ (cf. \eqref{E}). By an application of  the local trace inequality, the inverse inequality, and  \eqref{eq:appro}, we conclude that
\begin{align}\label{eq:1}
		\sum_{j=1}^p \sum_{e\in\E_h^I}& h_e^{2j-1} \norm{\left[\frac{\partial^j \hat{u}_h}{\partial\mathbf{n}_e^j}\right]}_e^2
		=\sum_{j=1}^{s-1}\sum_{e\in\E_h^I}h_e^{2j-1} \norm{\left[\frac{\partial^j (u-\hat{u}_h)}{\partial \mathbf{n}_e^j}\right]}_e^2
		+ \sum_{j=s}^{p} \sum_{e\in\E_h^I}  h_e^{2j-1} \norm{\left[\frac{\partial^j \hat{u}_h}{\partial\mathbf{n}_e^j}\right]}_e^2\notag\\
		\lesssim&\sum_{j=1}^{s-1}\sum_{K\in\T_h}h_K^{2j-1}\abs{u-\hat{u}_h}_{j,\pa K}^2 + \sum_{j=s}^{p} \sum_{K\in\T_h}  h_K^{2j-1}\abs{\hat{u}_h}_{j,\pa K}^2\notag\\
		\lesssim&\sum_{j=1}^{s-1}\sum_{K\in\T_h}h_K^{2j-1}\big(h_K^{-1}\abs{u-\hat{u}_h}_{j,K}^2+h_K\abs{u-\hat{u}_h}_{j+1,K}^2\big)+ \sum_{j=s}^{p} \sum_{K\in\T_h}  h_K^{2j-1}h_K^{-1}\abs{\hat{u}_h}_{j,K}^2\notag\\
		\lesssim& \;h^{2(s-1)}\norm{u}_s^2,
	\end{align}
and similarly,
		\begin{align}\label{eq:2}
			\sum_{\substack{j=2 \\ j \text{ even}}}^p\sum_{e\in\E_h^B}h_e^{2j-1} \norm{\frac{\partial^j \hat{u}_h}{\partial \mathbf{n}_e^j}}_e^2\lesssim h^{2(s-1)}\norm{u}_s^2.
		\end{align}
Then \eqref{eq:appro E} follows by combining  \eqref{E} and \eqref{eq:appro}-\eqref{eq:2}. This completes the proof.
\end{proof}

As a consequence of Lemma~\ref{lem:a_h}, we have the following quasi-optimality estimate for the discrete solution operator $T_h$.

\begin{lemma}\label{lem:cea}
	Under the conditions of Lemma~\ref{lem:a_h}, for any $u\in L^2(\Om)$, there holds
	\begin{align}\label{eq:cea}
		E_{\ga}(Tu,T_hu)\ls \inf_{w_h\in V_h}E_{\ga}(Tu,w_h).
	\end{align}
\end{lemma}
\begin{proof}
	For any $w_h\in V_h$, let $e_h=T_hu-w_h$. By Lemma~\ref{lem:a_h} and the definitions of $T$ and $T_h$, we have
	\begin{align*}
		\norme{e_h}_{\ga}^2
		&\ls a_h(e_h,e_h)=a(Tu-w_h,e_h)-J_1(w_h,e_h)-J_2(w_h,e_h)\\
		&\ls E_{\ga}(Tu,w_h)\norme{e_h}_{\ga}.
	\end{align*}
	Hence, by the triangle inequality, we have
	\begin{align*}
		E_{\ga}(Tu,T_hu)
		\le E_{\ga}(Tu,w_h)+\norme{e_h}_{\ga}
		\ls E_{\ga}(Tu,w_h),
	\end{align*}
	which implies \eqref{eq:cea}. This completes the proof.
\end{proof}

The following lemma provides estimates for the weak form of the operator error $T-T_h$.

\begin{lemma}\label{lem:T-T_h} 
	Let $s_1,s_2\in\{1,2,\cdots,p+1\}\cup\{3/2\}$. Under the conditions of Lemma~\ref{lem:a_h}, we have, for any $u, v\in L^2(\Omega)$ satisfying $Tu\in \He^{s_1}(\Omega), Tv\in \He^{s_2}(\Omega)$,
	\begin{align}\label{eq:T-T_h}
		\abs{((T-T_h)u,v)}\lesssim h^{s_1+s_2-2}\norm{Tu}_{s_1}\norm{Tv}_{s_2}.
	\end{align}
\end{lemma}
\begin{proof}
	By the definitions of $T$ and $T_h$ (see \eqref{T} and \eqref{T_h}), we have
	\begin{equation}\label{eq:property}
		a_h(T_hu,v_h)=a(Tu,v_h) \quad \forall v_h\in V_h.
	\end{equation}
	Using \eqref{T}, \eqref{eq:property}, and \eqref{eq:a_h}, we have
	\begin{align*}
		((T-T_h)u,v)&=a((T-T_h)u,Tv)\\
		&=a((T-T_h)u,Tv-T_hv)+a((T-T_h)u,T_hv)\\
		&=a((T-T_h)u,Tv-T_hv)+a_h(T_hu,T_hv)-a(T_hu,T_hv)\\
		&=a((T-T_h)u,Tv-T_hv)+J_1(T_hu,T_hv)+J_2(T_hu,T_hv).	
	\end{align*}
	Therefore, by the Cauchy-Schwarz inequality, Lemma~\ref{lem:cea}, and \eqref{eq:appro E}, we obtain
	\begin{align*}
		\abs{((T-T_h)u,v)}\leq E_{\ga}(Tu,T_hu)E_{\ga}(Tv,T_hv)
		\ls h^{s_1+s_2-2}\norm{Tu}_{s_1}\norm{Tv}_{s_2}.
	\end{align*}
	This completes the proof of the lemma.
\end{proof}

The following lemma says that $T_h \rightarrow T$ in operator norm as $h \rightarrow 0$. 
\begin{lemma}\label{lem:T-T_h L2}
	Under the conditions of Lemma~\ref{lem:a_h}, we have
\begin{equation*}
	\|T-T_h\|_{\mathcal{L}(L^2(\Omega),L^2(\Omega))}\lesssim h,
\end{equation*}\end{lemma}
\begin{proof} Since $\Om$ is bounded and Lipschitz,
the regularity result from \cite{Jerison1995} 
	shows that $T\in \mathcal{L}(L^2(\Omega),H^{\frac{3}{2}}(\Omega))$. Then \eqref{eq:T-T_h} implies that
\begin{equation*}
	\|T-T_h\|_{\mathcal{L}(L^2(\Omega),L^2(\Omega))}\ls\sup_{0\neq u,v\in L^2(\Om)}\frac{h\norm{Tu}_{\frac32}\norm{Tv}_{\frac32}}{\norm{u}\norm{v}} \lesssim h\|T\|_{\mathcal{L}(L^2(\Omega),H^\frac32(\Omega))}^2.
\end{equation*}
This completes the proof of the lemma.
\end{proof}
 
 Since $T$ and $T_h$ are selfadjoint and compact, we can use the spectral theory for compact operators stated in \cite[Theorems 7.3-7.4]{babuska1991} to give the general error estimates for the eigenvalues and eigenvectors.

\subsection{General error estimates of CIP-FEM} Let  $\la$ be an eigenvalue of \eqref{VP} with multiplicity $m\ge 1$ by which we mean that $\mu=\la^{-1}$ is an
 eigenvalue of $T$ with multiplicity $m$.  Owing to the norm convergence $T_h$ to $T$ as $h \rightarrow 0$,  $m$ eigenvalues of \eqref{VP-CIP}, say $\la_{1,h},\cdots,\la_{m,h}$, will converge to $\la$. The $\la_{j,h}$ are counted according to the multiplicities of  $\mu_{j,h}=\la_{j,h}^{-1}$ as eigenvalues of $T_h$. Define eigenspaces $E_\la$ and $E_{\la,h}$ as follows:
 \eqn{E_\la=\mathrm{span}\{u_1,\cdots,u_m\},\quad E_{\la,h}=\mathrm{span}\{u_{1,h},\cdots,u_{m,h}\},}
 where $u_1,\cdots,u_m$ are linearly independent unit eigenvectors corresponding to $\la$, and each $u_{j,h}$ is the unit eigenvector corresponding to $\la_{j,h}$. Clearly,
\begin{align*}
	E_\la=\ker(\mu-T),\quad E_{\la,h}=\sum_{j=1}^{m}\ker(\mu_{j,h}-T_h).
\end{align*}
The following theorem gives the optimal order error estimates between the elliptic eigenvalue problem \eqref{VP} and its CIP-FEM approximation \eqref{VP-CIP}.
\begin{theorem}\label{thm:CIP-FEM error estimates}
Suppose $\Om$ is convex and $u_1,\cdots,u_m\in H^{p+1}(\Omega)\cap H_0^1(\Omega)$. Let $u\in E_\la$
 be a unit eigenvector corresponding to $\la$. Then there exist constants $\ga_1$ and $\ga_2>0$ and a unit vector $u_h\in E_{\la,h}$ such that if $-\ga_1 \leq \ga_{j,e}^1 \lesssim 1$ $(e\in \E_h^I, 1\le j\le p)$ and $-\ga_2 \leq \ga_{j,e}^2 \lesssim 1$ $(e\in \E_h^B, 2\le j \text{ even}\le p)$,  then 	\begin{equation*}
		\norm{u-u_h}\lesssim C_{\la}h^{p+1},
	\end{equation*}
where $C_\la=\la^{-1}\max_{i=1}^m\norm{u_i}_{p+1}$. Moreover, the following error estimate for the eigenvalues holds,
	\begin{equation*}
		\abs{\la-\la_{j,h}}\lesssim \la\la_{j,h}C_{\la}^2h^{2p},\quad 1\le j\le m.
	\end{equation*}
\end{theorem}
\begin{proof}
	Applying \cite[Theorems~7.3 and~7.4 and Remark 7.5]{babuska1991}, there exists a unit vector $u_h\in E_{\la,h}$ such that
	\eq{\label{u-uh}
		\norm{u-u_h}&\ls\norm{(T-T_h)|_{E_\la}}_{\mathcal{L}(E_\la,L^2(\Omega))},}
	and we have
	\eq{\label{la-lah}	\abs{\mu-\mu_{j,h}}&\ls\sum_{i,j=1}^m\abs{((T-T_h)u_i,u_j)}+\norm{(T-T_h)|_{E_\la}}_{\mathcal{L}(E_\la,L^2(\Omega))}^2.}	
Since $\Om$ is convex, the regularity estimate gives $\norm{Tv}_2\ls \norm{v}$ for any $v\in L^2(\Omega)$. Moreover, for any $w\in E_\la$, we have $w=\la T w$, and hence  $Tw\in H^{p+1}(\Omega)$ and $\norm{Tw}_{p+1}\ls \la^{-1}\norm{w}_{p+1}\ls C_\la\norm{w}$. Therefore, Lemma~\ref{lem:T-T_h} implies that
	\begin{align*}
		\norm{(T-T_h)|_{E_\la}}_{\mathcal{L}(E_\la,L^2(\Omega))}&=\sup_{0\neq w\in E_\la}\sup_{0\neq v\in L^2(\Omega)}\frac{\abs{((T-T_h)w,v)}}{\norm{w}\norm{v}}\lesssim C_{\la}h^{p+1},\\
		\abs{((T-T_h)u_i,u_j)}&\ls h^{2p}\norm{Tu_i}_{p+1}\norm{Tu_j}_{p+1}\ls C_\la^2 h^{2p}.
	\end{align*}
By combining the above two estimates with \eqref{u-uh}-\eqref{la-lah}, and using the relations $\mu=\la^{-1}$ and $\mu_{j,h}=\la_{j,h}^{-1}$, we complete the proof.
\end{proof}

\begin{remark}
{\rm (a)} Explicit dependence of $C_\la$ on $\la$ can be given in some circumstances. For example, let $\Om$ be a cuboid. The expressions of the exact eigenfunctions yield $ \|u_i\|_{p+1} \ls \lambda^{(p+1)/2}\|u_i\| $, 
which implies that $C_\lambda\ls\lambda^{(p-1)/2}$. However, the dependence of the error bound on $\la$ is not fully explicit, as the implicit constant hidden in $\ls$ may also depend on $\la$.

{\rm (b)} The general error estimates in Theorem~\ref{thm:CIP-FEM error estimates} for the CIP-FEM are  the same as those for the standard FEM of the same order. In the next two sections, we will prove that, 
 on Cartesian grids in 1D, 2D, and 3D, by suitably choosing the penalty parameters, the CIP-FEM can improve the eigenvalue approximation from $\OO(h^{2p})$ to $\OO(h^{2p+2})$ for any $p\ge 1$.
 
 {\rm (c)} Reference \cite[Theorem 2]{SoftFEM2021} gave similar results to Theorem~\ref{thm:CIP-FEM error estimates} for the  SoftFEM on tensor-product and simplicial meshes. It was also shown that by taking $\ga_{1,e}^1=-\frac1{12}$, the linear SoftFEM in 1D can improve the eigenvalue approximation from $\OO(h^2)$ to $\OO(h^4)$.

\end{remark}

\section{Eigenvalue enhancement in one dimension}\label{section4}
In this section, we establish the superconvergence results for eigenvalue approximations obtained by the CIP-FEM for the one-dimensional problem \eqref{laplace} on equidistant meshes. By appropriately tuning the penalty parameters associate with the jumps of $p$-th order normal derivative, the accuracy of the CIP-FE eigenvalue approximation can be increased by second order in $h$. We assume that $\Omega=(-1,1)$, the exact eigenvalues and eigenfunctions are given by
\begin{equation*}
	\lambda_m=\left(\frac{m\pi}{2}\right)^2,
	\qquad
	u_m(x)=\sin\frac{m\pi(x+1)}{2},
	\qquad m=1,2,\cdots .
\end{equation*}

\subsection{Matrix form and a local generalized matrix eigenvalue problem}
In this subsection, we first write the discrete eigenvalue problem \eqref{VP-CIP} in matrix form and then introduce a local generalized matrix eigenvalue problem whose eigenvalues serve to express the CIP-FE eigenvalues.

For simplicity, we suppose that $\mathcal{T}_h=\{[(j-1)h,jh]: \, j\in\mathbb{Z}, \, 1-n\le j \le n\}$, where $n\in\mathbb{Z}^+$, $n\geq 3$, and $h=\frac{1}{n}$. Then the set of global nodes of the $p$-th order finite element space $V_h$ is $\N_h = \{ x_i := \frac{i}{np}: \, i\in\mathbb{Z}, \, -np < i < np \}$, noting that $x_{-np} = -1$ and $x_{np} = 1$ are boundary nodes. For each node $x_i\in\mathcal{N}_h$, we denote by $\phi_i=\phi_{x_i}\in V_h$ the corresponding nodal basis function satisfying $\phi_i(x_j)=\delta_{ij}$. 

To carry out the one-dimensional analysis, we consider a simplified CIP-FEM in which the penalty is imposed only on the jumps of the $p$-th normal derivative across interior interfaces. Moreover, when $p$ is even, an additional boundary penalty involving the $p$-th normal derivative is introduced. More precisely, 
\begin{align}
	 J_1(u,v)&:=\sum_{e\in\E_h^I} \ga_{p,e}^1 h^{2p-1} \left<\left[\frac{\partial^p u}{\partial\mathbf{n}_e^p}\right], \left[\frac{\partial^p v}{\partial\mathbf{n}_e^p}\right]\right>_e,\label{simple eJ1}\\
	 J_2(u,v)&:= \sum_{e\in\E_h^B} \ga_{p,e}^2 h^{2p-1} \left<\frac{\partial^{p} u}{\partial \mathbf{n}_e^{p}}, \frac{\partial^{p} v}{\partial \mathbf{n}_e^{p}}\right>_e, \quad \ga_{p,e}^2\equiv 0 \text{ if $p$ is odd}.\label{simple eJ2}
\end{align}
The corresponding generalized matrix eigenvalue problem of the CIP-FEM \eqref{VP-CIP} reads:
\begin{equation}\label{1deq:global-eig}
	\mathbf{A}\mathbf{U} = \lambda_h\,\mathbf{M} \mathbf{U},
\end{equation}
where \(\mathbf{A} := \mathbf{K} + \mathbf{J}\). The entries of the stiffness, mass, and penalty matrices are given by
\begin{equation*}
	\mathbf{K}_{ij} = a(\phi_{i}, \phi_{j}), \quad
	\mathbf{M}_{ij} = (\phi_{i}, \phi_{j}), \quad
	\mathbf{J}_{ij} =  J_1(\phi_{i}, \phi_{j})+J_2(\phi_{i}, \phi_{j}),
\end{equation*}
for all $i,j = -np+1, \ldots, np-1$. $\la_h$ in \eqref{1deq:global-eig} corresponds to the discrete approximation of the exact eigenvalue $\la$, and
\begin{equation*}
	\mathbf{U} := (U_{-np+1}, \ldots, U_0, \ldots, U_{np-1})^T \in \mathbb{R}^N \text{ with } N= 2np-1,
\end{equation*}
is the coefficient vector of the discrete eigenfunction \(u_h\) in the nodal basis  of the finite element space \(V_h\).

\begin{remark}
	{\rm (a)} In the theoretical analysis below, we assume that
\eqn{\ga_{p,e}^1\equiv\ga\;\forall e\in\E_h^I\quad\text{and}\quad \ga_{p,e}^2\equiv
\begin{cases}2\ga, &p \text{ even,}\\
0, &p \text{ odd,}
\end{cases}\;\forall e\in\E_h^B,} 
where $\ga$ is a constant to  be specified later.
	
	{\rm (b)} Adding penalty terms on jumps of derivatives lower than $p$ (for $p \geq  2$) as in \eqref{eJ1}-\eqref{eJ2} may further reduce  the eigenvalue error, while explicit formulas for the penalty parameters are not easy to find for general $p$. We will investigate this in a future work. 
\end{remark}

Note that the exact eigenfunction can be rewritten as $u_m(x)=\mathrm{Im} \tilde u_m(x)$, where $\tilde u_m(x):= e^{\bfi\frac{m\pi x}{2}}e^{\bfi\frac{m\pi}{2}}$ is a Bloch wave. It is clear that $\tilde u_m(x_{i+jp})=e^{\bfi j\sqrt{\la_m}h}\tilde u_m(x_i), 0\le i\le p-1,  j\in\mathbb{Z}$.   For  CIP-FEM, we seek an  eigenvector in a similar pattern. For example, for the linear CIP-FEM ($p=1$), the CIP-FE equation at a node away from the boundary has the same form as that at $x_0$, which is (see e.g. \cite[(3.2)--(3.3)]{SoftFEM2021})
\eqn{
(2+6\ga)U_0-(1+4\ga)(U_{-1}+U_1)+\ga(U_{-2}+U_2)=\frac{\la_h h^2}{6}(4U_0+U_{-1}+U_1).} 
Ignoring the boundary condition, to find the approximate eigenvalue $\la_h$ approximating $\la=\la_m$, we may assume that the eigenvector is a Bloch wave of the form $\tilde U_j=e^{\bfi jt}\tilde U_0$ with  $t=\sqrt{\la}h.$  Then  the generalized matrix eigenvalue problem reduces to a local equation at $x_0$ only:
 \eqn{\big((2+6\ga)-(1+4\ga)(e^{-\bfi t}+e^{\bfi t})+\ga(e^{-2\bfi t}+e^{2\bfi t})\big)\tilde U_0=\frac{ \la_hh^2}{6}
\big(4+e^{-\bfi t}+e^{\bfi t}\big)\tilde U_0,}
 which yields the relationship between the discrete and exact eigenvalues (see also \cite[Lemma~1]{SoftFEM2021}) \eqn{\la_h h^2=\frac{6(1+3\ga-(1+4\ga)\cos t+\ga \cos(2t))}{2+\cos t },}
  and gives all discrete eigenvalues of \eqref{1deq:global-eig} by taking $\la=(\frac{m\pi}{2})^2$ for $m=1,2,\cdots,2n-1$.  Meanwhile, we may take $U_j=\alpha\mathrm{Re}\tilde U_j+\beta\mathrm{Im}\tilde U_j$ and choose constants $\alpha$ and $\beta$ so as to satisfy the homogeneous Dirichlet boundary condition. We remark that such an idea of using Bloch wave is widely used in the dispersion analysis of FEM or CIP-FEM for wave scattering problems \cite{MA1,dispersion,Arnaud1999Dispersion}.

For general $p$, by a similar idea, we may reduce the eigenvalue problem \eqref{1deq:global-eig} to a local problem at nodes in $\X_g:=\{x_0,\ldots,x_{p-1}\}$ (which is called ``a generating set of $\N_h$" in the dispersion analysis of CIP-FEM for Helmholtz equation \cite[Definition 2.2]{dispersion}). Specifically, ignoring the boundary condition, we may assume that the eigenvector is a Bloch wave satisfying:
\begin{equation}\label{blochU}
	\tilde U_{i+j p} = e^{\bfi j t}  \tilde U_i,\quad t=\sqrt{\la}h, \quad 0 \leq i \leq p-1,\;  j\in\mathbb{Z},
\end{equation}
leading the following  local generalized matrix eigenvalue problem: 

	\begin{equation}\label{1deq:local-eig}
		\mathbf{A}^{\mathrm{loc}}(t)\, \mathbf{U}_h^{\mathrm{loc}} = \la_h^\loc\, h^2\, \mathbf{M}^{\mathrm{loc}}(t)\, \mathbf{U}_h^{\mathrm{loc}},
	\end{equation}
where $\mathbf{U}_h^{\mathrm{loc}}:=(\tilde U_0,\cdots,\tilde U_{p-1})^T$. The local stiffness matrix $\mathbf{A}^{\mathrm{loc}}$ and mass matrix $\mathbf{M}^{\mathrm{loc}}$  depend on $t$ and are given in the following lemma. The proof is straightforward and similar to that of \cite[Lemma 3.1]{dispersion}; it is therefore omitted here.
\begin{lemma}\label{lem:1d local problem}
	Let $B(u,v):=\int_0^1 uv\rmd x$  and $\{l_i\}_{0\leq i\leq p}$ be the nodal basis of the $p$-th order Lagrange finite element on $[0,1]$, i.e., $l_i\in\mathbb{Q}_p$ satisfies $l_i(\frac{j}{p})=\delta_{ij} (0\leq i,j\leq p)$. Then, for $1\le i,j\le p-1$, we have
	\begin{align*}
		\mathbf{A}^{\mathrm{loc}}_{1,1}(t) &= 2B(l_0',l_0') + 2\cos t\, B(l_p',l_0') \\
		&\quad + 2p^{2p}\left( 2 - (-1)^p - 2(1 - (-1)^p)\cos t - (-1)^p \cos 2t \right) \gamma, \\
		\mathbf{A}^{\mathrm{loc}}_{1,j+1}(t) &= B(l_j',l_0') + e^{-\bfi t} B(l_j',l_p') \\
		&\quad + (-1)^j \tbinom{p}{j} p^{2p} \left( 2 - (-1)^p + (2(-1)^p - 1) e^{-\bfi t} - e^{\bfi t} - (-1)^p e^{-2\bfi t} \right) \gamma, \\
		\mathbf{A}^{\mathrm{loc}}_{i+1,1}(t) &= \mathbf{conj}(\mathbf{A}^{\mathrm{loc}}_{1,i+1}(t)), \\
		\mathbf{A}^{\mathrm{loc}}_{i+1,j+1}(t) &= B(l_i',l_j') + 2(-1)^{i+j} \tbinom{p}{i} \tbinom{p}{j} p^{2p}(1 - \cos t) \gamma, \\
		\mathbf{M}^{\mathrm{loc}}_{1,1}(t) &= 2B(l_0,l_0) + 2\cos t\, B(l_p,l_0), \\
		\mathbf{M}^{\mathrm{loc}}_{1,j+1}(t) &= B(l_j,l_0) + e^{-\bfi t} B(l_j,l_p), \\
		\mathbf{M}^{\mathrm{loc}}_{i+1,1}(t) &= \mathbf{conj}(\mathbf{M}^{\mathrm{loc}}_{1,i+1}(t)), \\
		\mathbf{M}^{\mathrm{loc}}_{i+1,j+1}(t) &= B(l_i,l_j).
	\end{align*}
\end{lemma}
Since $\mathbf{A}^{\mathrm{loc}}$ is Hermitian and $\mathbf{M}^{\mathrm{loc}}$ is Hermitian and positive definite, the eigenvalues to the local problem \eqref{1deq:local-eig} are real.
We will show in Theorem~\ref{thm:local=global} that the eigenpairs of the CIP-FEM \eqref{1deq:global-eig} can be expressed by those of the local eigenvalue problem \eqref{1deq:local-eig}. Before do that, we first give some preliminary lemmas.

For $t=\sqrt{\la_m}h$, denote by $0\leq\la^\loc_{1,h}(t)\leq\cdots\leq\la^\loc_{p,h}(t)$ the $p$ eigenvalues to the local eigenvalue problem \eqref{1deq:local-eig}, and by $\mathbf{U}^{\mathrm{loc}}_{1,h}(t),\cdots,\mathbf{U}^{\mathrm{loc}}_{p,h}(t)$ the corresponding local eigenvectors. 
For a sufficiently small penalty parameter $\ga$, we have the following properties of eigenvalues of the local eigenvalue problem \eqref{1deq:local-eig}, whose proofs are given in Appendix~\ref{appendix:properties of eig}.
\begin{lemma}\label{lem:properties of eig}
	There exist constants $\ga_a,\ga_b>0$ such that if $-\ga_a\leq\ga\leq\ga_b$, then all eigenvalues of the local eigenvalue problem \eqref{1deq:local-eig} are real, nonnegative, and simple. Furthermore, the following estimate holds:
	\begin{equation*}
		(-1)^{j+1}(\la_{j,h}^\loc)'(t)>0, \quad 0<t<\pi, \quad 1\leq j\leq p,
	\end{equation*}
	that is $\la_{j,h}^\loc(t)$ is increasing in $t$ if $j$ is odd and decreasing if $j$ is $even$.
\end{lemma}

\begin{remark}
	 By some lengthy calculations in addition to the proof of Lemma~\ref{lem:properties of eig} in the appendix, it can be shown that we can take  $\ga_a=-2\ga_p$ with $\ga_p=-\frac{1}{2p+1}\big(\frac{p!}{(2p)!}\big)^2$, so that the range $-\ga_a\leq\ga\leq\ga_b$ contains the parameter $\ga_p$, which improves the accuracy of each discrete eigenvalue by two orders in $h$ (see Theorem~\ref{main}). For simplicity of presentation, we omit the details.
\end{remark}

For $t\in\mathbb R$, define
\begin{align*}
	R(t)=
	\begin{pmatrix}
		e^{-\bfi t} & \bm 0^T\\
		\bm 0 & J_{p-1}
	\end{pmatrix},
	\quad
	J_{p-1} =
	\begin{pmatrix}
		0 & \cdots & 0 & 1 \\
		0 & \cdots & 1 & 0 \\
		\vdots & & \vdots & \vdots \\
		1 & \cdots & 0 & 0
	\end{pmatrix},
\end{align*}
where $\bm{0}\in\mathbb{R}^{p-1}$ is the zero vector and $R(t)=(e^{-\bfi t})$ if $p=1$. It is clear that $R(t)\bm{v}=(e^{-\bfi t}v_0, v_{p-1},\cdots, v_1)^T$ for any $\bm{v}=(v_0,v_1,\cdots,v_{p-1})^T\in \mathbb{C}^p$. Let $R_i=R(i\pi)$ for $1\le i\le p$. 
The following lemma gives some properties of the local eigenvectors, whose proof is given in the Appendix~\ref{appendix:properties of eigenvector}.

\begin{lemma}\label{lem:properties of eigenvector}
	Under the conditions of Lemma~\ref{lem:properties of eig}, for $t\in\mathbb R$ and $1\leq j\leq p$, the local eigenvectors $\mathbf U_{j,h}^{\rm loc}(t)=(\tilde U_0,\cdots,\tilde U_{p-1})^T$ satisfy
	\begin{align}\label{eq:properties of eigenvector 1}
		\tilde U_{p-r}\overline{\tilde U_0}
		=e^{\bfi t}\overline{\tilde U_r}\tilde U_0,
		\qquad 1\le r\le p-1.
	\end{align}
	Moreover, for $t=i\pi$,  the following relations hold,
	\begin{align}
		R_i\mathbf U_{i,h}^{\rm loc}(i\pi)
		&=(-1)^p\mathbf U_{i,h}^{\rm loc}(i\pi),
		&&1\le i\le p,\label{eq:properties of eigenvector 2}\\
		R_i\mathbf U_{i+1,h}^{\rm loc}(i\pi)
		&=(-1)^{p+1}\mathbf U_{i+1,h}^{\rm loc}(i\pi),
		&&1\le i\le p-1.\label{eq:properties of eigenvector 3}
	\end{align}
\end{lemma}

Let $\tilde{\mathbf U}=(\tilde U_{-np+1},\ldots,\tilde U_{np-1})^T$ be the Bloch-wave expansion of the local eigenvector $\mathbf{U}_h^{\mathrm{loc}}$ according to \eqref{blochU} and let
\begin{align}\label{alphabeta}
	\mathbf{U}_h=\alpha\mathrm{Re}\tilde{\mathbf U}+\beta\mathrm{Im}\tilde{\mathbf U}
\end{align}
be the ``global" eigenvector, where $\alpha$ and $\beta$ are parameters  chosen so that $\alpha\mathrm{Re}\tilde{U}_{-np}+\beta\mathrm{Im}\tilde{U}_{-np}=0$ and $\|\sum_{j=-np+1}^{np-1}(\mathbf{U}_h)_j\phi_j\|=1$. Noting that $\tilde{U}_{np}=e^{\bfi 2n t}\tilde{U}_{-np}=e^{\bfi m\pi}\tilde{U}_{-np}=(-1)^m\tilde{U}_{-np}$ if $t=\sqrt{\la_m}h$, we also have $\alpha\mathrm{Re}\tilde{U}_{np}+\beta\mathrm{Im}\tilde{U}_{np}=0$. For the local eigenvector $\mathbf{U}^{\mathrm{loc}}_{i,h}(t)$, the corresponding global eigenvectors obtained by the above Bloch-wave expansion process is denoted by $\mathbf{U}_{i,h}(t), i=1,\cdots,p$. The following theorem shows that the eigenpairs of the global problem \eqref{1deq:global-eig} can be expressed in terms of those of the local problem \eqref{1deq:local-eig}.

\begin{theorem}\label{thm:local=global}
	Let $t=t_m=\sqrt{\la_m}h$. Under the conditions of Lemma~\ref{lem:properties of eig}, for $1\le m\le 2np-1$, the $m$-th CIP-FE eigenpair $(\la_{m,h},u_{m,h})$ to \eqref{1deq:global-eig} can be expressed by:
	
	{\rm (a)} for $i=1,\cdots,p$ and $m=2(i-1)n+1,\cdots,2in-1$,  $(\la_{m,h},u_{m,h})=(\la^\loc_{i,h}(t_m),\mathbf{U}_{i,h}(t_m))$; 
	
	{\rm (b)} for $i=1,\cdots,p-1$ and $m=2in$,  $(\la_{m,h},u_{m,h})=(\la^\loc_{i,h}(t_m),\mathbf U_{i,h}(t_m))$ if $p+i$ is odd, and $(\la_{m,h},u_{m,h})=(\la^\loc_{i+1,h}(t_m),\mathbf U_{i+1,h}(t_m))$ if $p+i$ is even. 
\end{theorem}
\begin{proof}
	We first show that the above Bloch-wave expansion process maps certain eigenpairs of \eqref{1deq:local-eig} to eigenpairs of \eqref{1deq:global-eig}. For case (a), we provide the proof for odd $p$ in Steps 1-3, and sketch the proof for even $p$ in Step 4, by indicating the differences. We then provide the proof for case (b) in Step 5. Finally, we establish the precise correspondence between these local eigenpairs and the global eigenpairs in Step 6. 
	
	{\it Step 1. Notation simplification.}
	Denote the first to $(2np-1)$-th rows of $\left(\mathbf{K}+\mathbf{J}\right)\tilde{\mathbf U} - \lambda_h\,\mathbf{M} \tilde{\mathbf U}$ as $\{\mathbf{eq}_k\}_{k=-np+1}^{np-1}$, which correspond to nodes $\{x_k\}_{k=-np+1}^{ np-1}$. Similarly, denote the local equations associated to $\{x_i\}_{i=0}^{p-1}$ in \eqref{1deq:local-eig} as $\{\mathbf{eq}^{\mathrm{loc}}_i\}_{i=0}^{p-1}$. It is clear that $\mathbf{eq}^{\mathrm{loc}}_i=0 \; \forall 0\leq i\leq p-1$.
	
	{\it Step 2. Analyzing the equations away from the boundary.}
	We consider $\{\mathbf{eq}_k\}_{k=-(n-2)p+1}^{(n-2)p-1}$ which are not influenced by the boundary conditions. Following the similar derivation in \cite[Lemma 3.1]{dispersion}, we obtain
	\begin{equation*}
		\mathbf{eq}_i=h^{-1}\mathbf{eq}^{\mathrm{loc}}_i, \; \mathbf{eq}_{i+jp}=e^{\bfi jt}\mathbf{eq}_i, \; 0\leq i\leq p-1, \; -(n-2)p+1\leq i+jp\leq (n-2)p-1,
	\end{equation*}
	which together with the definition of $\mathbf{U}_h$ gives that $\left(\mathbf{K}+\mathbf{J}\right)\mathbf{U}_h - \la_h\mathbf{M} \mathbf{U}_h=0$ holds for the rows corresponding to nodes $\{x_k\}_{k=-(n-2)p+1}^{(n-2)p-1}$.
	
	{\it Step 3. Analyzing the equations near the boundary.}
	Suppose that $p$ is odd and $m=2(i-1)n+1,\cdots,2in-1$, $i=1,\cdots,p$, which implies $t=\sqrt{\la_m}h\notin\pi\mathbb{Z}$. We consider $\{\mathbf{eq}_k\}_{k=-np+1}^{-(n-2)p}$ and $\{\mathbf{eq}_k\}_{k=(n-2)p}^{np-1}$. Owing to the symmetry, we take the equations associated to $\{x_k\}_{k=-np+1}^{-(n-2)p}$ as examples and omit the derivations of other entries. Note that the $p$-th derivative of the nodal basis function $l_i (0\le i\le p)$ on $[0,1]$ is $l_i^{(p)}=(-1)^{p-i}\tbinom{p}{i}p^p$. Let $t_h = \sqrt{\la_{i,h}^\loc(t_m)}h$. After lengthy but straightforward calculations, we derive that, for $1 \leq i \leq p-1$,
	\begin{align*}
		\mathbf{eq}_{-(n-2)p}
		&=\big(\mathbf{eq}_{-(n-2)p}+ J_1(\phi_{-np},\phi_{-(n-2)p})\tilde U_{-np}\big)- J_1(\phi_{-np},\phi_{-(n-2)p})\tilde U_{-np}\\
		&= h^{-1} e^{-\bfi (n-2)t} \cdot \mathbf{eq}^{\mathrm{loc}}_0 
		+ h^{-1} p^{2p} \ga (-1)^p \tilde U_{-np},\\
		\mathbf{eq}_{-(n-1)p+i}
		&= h^{-1} e^{-\bfi (n-1)t} \cdot \mathbf{eq}^{\mathrm{loc}}_i
		+ h^{-1} p^{2p} \ga (-1)^i \tbinom{p}{i} \tilde U_{-np},\\
		\mathbf{eq}_{-(n-1)p}
		&= h^{-1} e^{-\bfi (n-1)t} \cdot \mathbf{eq}^{\mathrm{loc}}_0 
		- h^{-1} \bigg( B(l_p', l_0') \tilde U_{-np} 
		- t_h^2 B(l_p, l_0) \tilde U_{-np} \\
		&\quad+ p^{2p} \ga  \Big(
		\tilde U_{-(n-1)p}
		+ \sum_{j=1}^{p-1} (-1)^p (-1)^j \tbinom{p}{j} \tilde U_{-np+j}
		+ 2 \left( (-1)^p - 1 \right) \tilde U_{-np} \\
		&\quad- \sum_{j=1}^{p-1} (-1)^p (-1)^j \tbinom{p}{j} \tilde U_{-(n+1)p+j}
		-  (-1)^p\tilde U_{-(n+1)p} 
		\Big)\bigg), \\		
		\mathbf{eq}_{-np+i} 
		&= h^{-1} e^{-\bfi nt} \cdot \mathbf{eq}^{\mathrm{loc}}_i 
		- h^{-1}\bigg( B(l_i', l_0') \tilde U_{-np} 
		- t_h^2 B(l_i, l_0) \tilde U_{-np} \\
		&\quad+ p^{2p} \ga (-1)^{i-p} \tbinom{p}{i} \Big(
		 \tilde U_{-(n-1)p}
		+ \sum_{j=1}^{p-1} (-1)^p(-1)^{j} \tbinom{p}{j} \tilde U_{-np+j}
		+ (2(-1)^p - 1) \tilde U_{-np}\\
		&\quad- \sum_{j=1}^{p-1} (-1)^p(-1)^{j} \tbinom{p}{j} \tilde U_{-(n+1)p+j}
		- (-1)^p\tilde U_{-(n+1)p}
		\Big)\bigg),
	\end{align*}
	It remains to prove $\alpha\mathrm{Re}\,\mathbf{eq}_k+\beta\mathrm{Im}\,\mathbf{eq}_k=0\;\forall -np+1\leq k\leq -(n-2)p$, where $\alpha$ and $\beta$ are defined in \eqref{alphabeta}. Since $\mathbf{eq}^{\mathrm{loc}}_i=0\;\forall0\leq i\leq p-1$ and $\alpha\mathrm{Re}\tilde U_{-np}+\beta\mathrm{Im}\tilde U_{-np}=0$ hold, we turn to prove that
	\begin{equation}\label{eq:a1}
		\alpha\mathrm{Re}\,\mathbf{eq}(*) + \beta\mathrm{Im}\,\mathbf{eq}(*) = 0,
	\end{equation}
	where
	\begin{align}\label{eq(*)}
		\mathbf{eq}(*) :=& \tilde U_{-(n-1)p} + \sum_{j=1}^{p-1} (-1)^p(-1)^j \tbinom{p}{j}(\tilde U_{-np+j}-\tilde U_{-(n+1)p+j}) - (-1)^p \tilde U_{-(n+1)p}.
	\end{align}
	Without loss of generality, we assume that $\alpha=\tilde{\alpha}\mathrm{Im}\,\tilde U_{-np}$ and $\beta=-\tilde{\alpha}\mathrm{Re}\,\tilde U_{-np}$, where $\tilde{\alpha}\neq0$. Then \eqref{eq:a1} can be simplified to proving
	\begin{align*}
		\mathrm{Im}\,\tilde U_{-np}\cdot\mathrm{Re}\,\mathbf{eq}(*)-\mathrm{Re}\,\tilde U_{-np}\cdot\mathrm{Im}\,\mathbf{eq}(*)= - \mathrm{Im}\,\bigl(\mathbf{eq}(*)\cdot\overline{\tilde U_{-np}}\bigr)=0.
	\end{align*}
	From \eqref{blochU} and the fact that $p$ is odd, we obtain
	\begin{align*}
		\mathbf{eq}(*)\cdot\overline{\tilde U_{-np}} &= e^{\bfi t} \tilde U_{0} \overline{\tilde U_{0}} 
		- \sum_{j=1}^{p-1} (-1)^j \tbinom{p}{j} \big(\tilde U_{j} \overline{\tilde U_{0}} - e^{-\bfi t} \tilde U_{j} \overline{\tilde U_{0}}\big)
		+ e^{-\bfi t} \tilde U_{0} \overline{\tilde U_{0}}\\
		&=2\cos t \tilde U_{0} \overline{\tilde U_{0}} + \sum_{j=1}^{p-1} (-1)^j \tbinom{p}{j}(e^{-\bfi t}-1)\tilde U_{j} \overline{\tilde U_{0}}.
	\end{align*}
	Taking the imaginary part of the above equation, we find that \eqref{eq:a1} holds, provided that we can prove
	\begin{equation}\label{eq:target}
		\mathrm{Im}\,\sum_{j=1}^{p-1}\left( -1 \right) ^j \tbinom{p}{j}( e^{-\bfi t}-1 ) \tilde U_j \overline{\tilde U_0}=0, \quad p~\text{odd}.
	\end{equation}
	Lemma~\ref{lem:properties of eigenvector} implies \eqref{eq:target}, and hence we have that $\left(\mathbf{K}+\mathbf{J}\right)\mathbf{U}_h - \la_h\mathbf{M} \mathbf{U}_h=0$ holds for the rows corresponding to nodes $\{x_k: k=\pm(n-2)p,\pm((n-2)p+1),\cdots, \pm(np-1)\}$ for odd $p$.
	
	{\it Step 4. Analyzing the case of even $p$.} Suppose that $p$ is even. Following the lines in Step~3, we need to prove the following identity holds:
	\begin{equation}\label{eq:target even}
		\mathrm{Im}\,\sum_{j=1}^{p-1}\left( -1 \right) ^j \tbinom{p}{j}( e^{-\bfi t}+1 ) \tilde U_j \overline{\tilde U_0}=0, \quad p~\text{even}.
	\end{equation}
	Lemma~\ref{lem:properties of eigenvector} implies \eqref{eq:target even}, and hence we have that $\left(\mathbf{K}+\mathbf{J}\right)\mathbf{U}_h - \la_h\mathbf{M} \mathbf{U}_h=0$ holds for the rows corresponding to nodes $\{x_k: k=\pm(n-2)p,\pm((n-2)p+1),\cdots, \pm(np-1)\}$ for even $p$.

	{\it Step 5. Analyzing the case of $t\in\pi\mathbb Z$.}
	Suppose that $m=2in$, $1\le i\le p-1$, so that $t=i\pi$. By Lemma~\ref{lem:properties of eigenvector}, for $t=i\pi$, $\mathbf U_{j,h}^{\rm loc}(t)=(\tilde U_0,\cdots,\tilde U_{p-1})^T$  have the following forms for $j=i$ and $j=i+1$, respectively,
	\begin{align}
		j=i:\quad &(-1)^i\tilde U_0=(-1)^p\tilde U_0, \qquad \tilde U_{p-r}=(-1)^p\tilde U_r, \qquad 1\leq r\leq p-1, \label{Uih}\\
		j=i+1:\quad &(-1)^i\tilde U_0=(-1)^{p+1}\tilde U_0, \quad \tilde U_{p-r}=(-1)^{p+1}\tilde U_r, \quad 1\leq r\leq p-1.\label{Ui+1h}
	\end{align}
	Since the local matrices are real and the corresponding eigenvalue is simple, the eigenvector can be chosen real. Therefore, $\mathbf U_{i,h}(i\pi)$ satisfies the homogeneous Dirichlet boundary conditions if $p+i$ is odd, and $\mathbf U_{i+1,h}(i\pi)$ if $p+i$ is even. 
	
	We first consider odd $p$. By \eqref{eq(*)}, \eqref{blochU}, and $\tilde U_0=0$, we obtain
	\begin{align*}
		\mathbf{eq}(*) &= \sum_{j=1}^{p-1} (-1)^p(-1)^j \tbinom{p}{j}\big(\cos(in\pi)-\cos(in\pi+i\pi)\big)\tilde U_j\\
		&=(-1)^{p+ni}(1-(-1)^i)\sum_{j=1}^{p-1}(-1)^j\tbinom{p}{j}\tilde U_j.
	\end{align*}
	If $i$ is even, the right hand side vanishes.
	If $i$ is odd, then $p+i$ is even. \eqref{Ui+1h} gives $\tilde U_{p-r}=\tilde U_r$, and the right hand side vanishes. For even $p$, the boundary penalty terms must also be taken into account. A similar derivation can be carried out for this case by combining the above argument with Step 4, and hence we omit the details. Therefore, the argument above together with Steps~3 and 4 yields $(\la_{i,h}^\loc(i\pi),\mathbf U_{i,h}(i\pi))$ is an eigenpair to \eqref{1deq:global-eig} if $p+i$ is odd, and $(\la_{i+1,h}^\loc(i\pi),\mathbf U_{i+1,h}(i\pi))$ is an eigenpair to \eqref{1deq:global-eig} if $p+i$ is even.
	
	{\it Step 6. Establishing the precise correspondence between local and global eigenpairs.}
	By Lemma~\ref{lem:1d local problem}, the local matrices are $2\pi$-periodic in $t$ and satisfy
	\[
	\mathbf A^{\rm loc}(-t)
	=\overline{\mathbf A^{\rm loc}(t)},
	\qquad
	\mathbf M^{\rm loc}(-t)
	=\overline{\mathbf M^{\rm loc}(t)}.
	\]
	Hence
	\[
	\la_{j,h}^\loc(t+2\pi)=\la_{j,h}^\loc(t),
	\qquad
	\la_{j,h}^\loc(2\pi-t)=\la_{j,h}^\loc(t).
	\]
	Combining these identities with Lemma~\ref{lem:properties of eig}, we obtain that $\la_{i,h}^\loc(t)$ is strictly increasing on $((i-1)\pi,i\pi)$ for every $1\le i\le p$. Moreover,we have
	\begin{align}\label{eq:la separated}
		\max_{0\le t\le\pi}\la_{i,h}^\loc(t)
		<
		\min_{0\le t\le\pi}\la_{i+1,h}^\loc(t),
		\quad 1\le i\le p-1.
	\end{align}
	For $m=2in$, the eigenvalue selected in Step~5 is either $\la_{i,h}^\loc(i\pi)$, or $\la_{i+1,h}^\loc(i\pi)$. By strict monotonicity and \eqref{eq:la separated}, it lies strictly between the eigenvalues selected for $m=2in-1$ and $m=2in+1$. Consequently, all the eigenvalues constructed in Steps~2--5 are strictly increasing with $m$. Their number is
	\[
	p(2n-1)+(p-1)=2np-1=\dim V_h.
	\]
	This completes the proof of the theorem.
\end{proof}

\begin{remark} As a consequence of this theorem, the CIP-FE eigenvalues is given as follows in an increasing order:
\begin{align}
\la^\loc_{1,h}(t_1),\cdots,\la^\loc_{1,h}(t_{2n-1}),
\la^\loc_{2,h}(t_{2n}),\cdots,\la^\loc_{2,h}(t_{4n}),\la^\loc_{3,h}(t_{4n+1}),\cdots,\la^\loc_{p,h}(t_{2np-1}),\; & p \text{ odd};\notag\\
\la^\loc_{1,h}(t_1),\cdots,\la^\loc_{1,h}(t_{2n}),
\la^\loc_{2,h}(t_{2n+1}),\cdots,\la^\loc_{2,h}(t_{4n-1}),\la^\loc_{3,h}(t_{4n}),\cdots,\la^\loc_{p,h}(t_{2np-1}),\;&p \text{ even}.\notag\end{align}
	
	For the reader's convenience, we take $p=1,2,3$ as examples to present explicit expressions for the eigenpairs of the CIP-FEM. When $p=1$, for $t=\sqrt{\la_m}h, \; m=1,\cdots,2n-1$, we have 
	\begin{equation*}
		\la_{1,h}^\loc(t)=\frac{6(1-\cos t)+12\gamma(1-\cos t)^2}{2+\cos t}h^{-2},\quad
		\mathbf{U}^{\mathrm{loc}}_{1,h}(t)=\bm1.
	\end{equation*} 
	Following the lines of Bloch-wave expansion, we obtain the eigenpairs of \eqref{1deq:global-eig}, which is same to \cite[Lemma 1]{SoftFEM2021}. 
	
	When $p=2$ and $-\ga_a\leq\ga<\frac{1}{240}$, for $t=t_m\notin\pi\mathbb{Z}, m=1,\cdots,4n-1$, we obtain
	\begin{align*}
		&\la_{1,h}^\loc(t)=\frac{4h^{-2}}{3-\cos t}(S_1-\sqrt{S_2}), \quad \la_{2,h}^\loc(t)=\frac{4h^{-2}}{3-\cos t}(S_1+\sqrt{S_2}),\\
		&\mathbf{U}^{\mathrm{loc}}_{i,h}(t)=
		\begin{pmatrix}
			(1+e^{-\bfi t})\big(\frac{8}{3}+64\gamma(1-\cos t)+\frac{h^2\la_{i,h}^\loc(t)}{15}\big)
			\\[2mm]
			\frac{14+2\cos t}{3}
			+64\gamma(1-\cos^2 t)
			-\frac{4-\cos t}{15}h^2\la_{i,h}^
			\loc(t)
		\end{pmatrix},~i=1,2,
	\end{align*}
	where $S_1=13+2\cos t+120\gamma(1-\cos t)(2+\cos t)$ and $S_2=S_1^2-15(3-\cos t)(1-\cos t)(1+24\gamma(1-\cos t))$. Specially, when $t=\pi$, we choose $\la_{1,h}^\loc(t_{2n})=(10+480\ga)h^{-2}$ and $\mathbf{U}^{\mathrm{loc}}_{1,h}(t_{2n})=(0,1)^T$ to expand the global solution.
 Therefore, the $4n-1$ global eigenvalues sorted in ascending order are $\la_{1,h}^\loc(t_1)<\cdots<\la_{1,h}^\loc(t_{2n})<\la_{2,h}^\loc(t_{2n+1})<\cdots<\la_{2,h}^\loc(t_{4n-1}).$

When $p=3$ and $-\ga_a\leq\gamma<\frac{1}{40320}$, for $t=\sqrt{\la_m}h\notin\pi\mathbb{Z}, m=1,\cdots,6n-1$, we have
\begin{align*}
	\la_{i,h}^\loc(t)&=\big(a+2\sqrt{S_3}\cos(\vartheta+2i\pi/3)\big)h^{-2}/3,\\
	\mathbf{U}^{\mathrm{loc}}_{i,h}(t)&=
	\begin{pmatrix}
		27h^2\la_{i,h}^\loc(10-h^2\la_{i,h}^\loc)(1-e^{-\bf it})
		\\[1mm]
		R_t(h^2\la_{i,h}^\loc)+3\bfi h^2\la_{i,h}^\loc(h^2\la_{i,h}^\loc+90)\sin t
		\\[1mm]
		-R_t(h^2\la_{i,h}^\loc)+3\bfi h^2\la_{i,h}^\loc(h^2\la_{i,h}^\loc+90)\sin t
	\end{pmatrix},\;i=1,2,3,
\end{align*}
where 
\begin{align*}
	a&=\frac{30(18-\cos t)+151200\gamma(1-\cos t)(3-\cos t)}{\cos t+4},\\
	b&=\frac{360(32+3\cos t)+1209600\gamma(1-\cos t)(13+2\cos t)}{\cos t+4},\\
	d&=\frac{25200(1-\cos t)\bigl(1+1440\gamma(1-\cos t)\big)}{\cos t+4}, \\
	S_3&=a^2-3b, \quad \vartheta=\frac13\arccos\bigg(\frac{2a^3-9ab+27d}{2S_3^{3/2}}\bigg), \\
	R_t(\lambda)&=(21-\cos t)\lambda^2-50(19+5\cos t)\lambda+2400(1-\cos t).
\end{align*}
Specially, when $t=\pi$, we choose $\la_{2,h}^\loc(t_{2n})=10h^{-2}$ and $\mathbf{U}^{\mathrm{loc}}_{2,h}(t_{2n})=(0,1,1)^T$; when $t=2\pi$, we choose $\la_{2,h}^\loc(t_{4n})=42h^{-2}$ and $\mathbf{U}^{\mathrm{loc}}_{2,h}(t_{4n})=(0,-1,1)^T$.
Therefore, the $6n-1$ global eigenvalues are $\la_{1,h}^\loc(t_1)<\cdots<\la_{1,h}^\loc(t_{2n-1})<\la_{2,h}^\loc(t_{2n})<\cdots<\la_{2,h}^\loc(t_{4n})<\la_{3,h}^\loc(t_{4n+1})<\cdots<\la_{3,h}^\loc(t_{6n-1})$.

When $\ga=0$, CIP-FEM reduces to the standard FEM. It is worth noting that \cite{Analyticalsolutions} derived explicit expressions for the finite element eigenpairs. For $p=1,2$, our results coincide with those in  \cite{Analyticalsolutions}. However, for the case $p=3$,  \cite{Analyticalsolutions} only provided a general derivation strategy, whereas we provide the explicit expressions here.
\end{remark}

\subsection{Eigenvalue enhancement}
	In this subsection, we present the superconvergence results for the eigenvalue approximations based on the local generalized matrix eigenvalue problem \eqref{1deq:local-eig}. By Theorem~\ref{thm:local=global}, we can turn to analyze the matrix $$\mathbf{D}^{\mathrm{loc}}(t,t_h):=\mathbf{A}^{\mathrm{loc}}(t)-t_h^2\,\mathbf{M}^{\mathrm{loc}}(t),\quad t_h:=\sqrt{\la_h^\loc}h.$$ According to \cite{dispersion}, we construct a transformation matrix $Q^\theta$ to simplify the matrix $\mathbf{D}^{\mathrm{loc}}(t,t_h)$. Given $\theta\in\mathbb{R}$,	let
\begin{align}\label{Q}
	Q^\theta :=&\left(
	\begin{array}{cccc}
		1 & c_1+e^{-\bfi \theta}d_1 &\ldots& c_{p-1}+e^{-\bfi \theta}d_{p-1}\\
		0&1&\ldots&0\\
		\vdots&\vdots &\ddots&\vdots\\
		0&0&\ldots&1
	\end{array}
	\right).
\end{align}
The explicit form of $c_i$ and $d_i$ reads
\begin{align*}
	c_i&=\frac{1}{2}\Big(\Phi_e\big(\frac i p\big)-\Phi_o\big(\frac i p\big)\Big),\quad 
	d_i=\frac{1}{2}\Big(\Phi_e\big(\frac i 	p\big)+\Phi_o\big(\frac i p\big)\Big),\quad 1\leq i\leq p-1,
\end{align*}
where
\begin{align*}
	\begin{array}{l}
		\Phi_e(x):=\sum_{j=1}^{N_e+1}\Big\{(-1)^jt^{-2j}\frac{2(2N_e+1)!}{(2N_e+2-2j)!}\sum_{m=0}^{2N_e+2-2j}\tbinom{2N_e+2j}{m-1+2j}\tbinom{2N_e+2-2j}{m}\\
		\qquad\qquad x^{2N_e+2-2j-m}(x-1)^m\Big\}\bigg/\sum_{j=1}^{N_e+1}\Big\{(-1)^jt^{-2j}{\frac{2(2N_e+2j)!}{(2N_e+2-2j)!(2j-1)!}}\Big\},\\
		\Phi_o(x):=\sum_{j=1}^{N_o}\Big\{(-1)^jt^{-2j}\frac{2(2N_o)!}{(2N_o+1-2j)!}\sum_{m=0}^{2N_o+1-2j}\tbinom{2N_o-1+2j}{m-1+2j}\tbinom{2N_o+1-2j}{m}\\
		\qquad\qquad x^{2N_o+1-2j-m}(x-1)^m\Big\}\bigg/\sum_{j=1}^{N_o}\Big\{(-1)^jt^{-2j}{\frac{2(2N_o-1+2j)!}{(2N_o+1-2j)!(2j-1)!}}\Big\},\\
		N_e :=  \big\lfloor \frac{p}2 \big\rfloor,~N_o := \big\lfloor \frac{p+1}2\big\rfloor.
	\end{array}
\end{align*}

The following lemma implies that the congruent transform of the matrix $\mathbf{D}^{\mathrm{loc}}(t,t_h)$ by $(Q^{t})^H$ (the conjugate transpose of $Q^{t}$) changes the $(1,i)$-th and $(i,1)$-th $(2\leq i\leq p)$ entries in $\mathbf{D}^{\mathrm{loc}}(t,t_h)$ to higher order terms in $t$ and $t_h$.
\begin{lemma}\label{tildeD} 
	The matrix
	$$\tilde{\mathbf{D}}^{\mathrm{loc}}(t,t_h):=Q^{t}\,\mathbf{D}^{\mathrm{loc}}(t,t_h)\,(Q^{t})^H$$	
	satisfies the following estimates: for $1\leq i,j\leq p-1$,
	\begin{subequations}
		\begin{align}
			&\tilde{\mathbf{D}}_{1,1}^{\mathrm{loc}}(t,t)=\bigg(\frac{1}{2p+1}\Big(\frac{p!}{(2p)!}\Big)^2+\gamma\bigg)t^{2p+2}+\OO(t^{2p+4}),\label{dija}\\
			&\tilde{\mathbf{D}}_{1,j+1}^{\mathrm{loc}}(t,t)=\OO(t^{p+2}),\qquad\tilde{\mathbf{D}}_{i+1,1}^{\mathrm{loc}}(t,t)=\OO(t^{p+2}),\label{dijb}\\
			&\tilde{\mathbf{D}}_{i+1,j+1}^{\mathrm{loc}}(t,t)
			=\int_0^1 l_i'l_j'\rmd x+\OO(t^2),\label{dijc}\\
			&\frac{\partial \tilde{\mathbf{D}}_{1,1}^{\mathrm{loc}}(t,t_h)}{\partial t_h}\bigg\vert_{t_h=t}=-2t+\OO(t^{2p+1}),\label{dijd}\\
			&\frac{\partial \tilde{\mathbf{D}}_{i+1,1}^{\mathrm{loc}}(t,t_h)}{\partial {t_h}}\bigg\vert_{t_h=t}=\OO(t),\qquad\quad\frac{\partial \tilde{\mathbf{D}}_{1,j+1}^{\mathrm{loc}}(t,t_h)}{\partial t_h}\bigg\vert_{t_h=t}=\OO(t),\label{dije}\\
			&\frac{\partial \tilde{\mathbf{D}}_{i+1,j+1}^{\mathrm{loc}}(t,t_h)}{\partial t_h}\bigg\vert_{t_h=t}=\OO(t),\label{dijf}
		\end{align}
	\end{subequations}
\end{lemma}
\begin{proof}
	Although the proof differs in detail from \cite[Lemma 3.6]{dispersion}, the general approach is similar. Therefore, we omit the proof.
\end{proof}
\begin{remark}
	Since the definitions of $t$ and $t_h$ differ from \cite{dispersion}, the Taylor expansions in \eqref{dije} and \cite[Lemma 3.6]{dispersion} are different. Moreover, we observe that the Taylor expansion in \eqref{dijd} changes from $2t+\OO(t^{2p+1})$ to $-2t+\OO(t^{2p+1})$, while the remaining conclusions remain unchanged.
\end{remark}

The following lemma provides a variant of the implicit function theorem tailored to our analysis.

\begin{lemma}\label{implicit thm}
	Let $p\ge1$ be an integer, and let
	$F:[0,b_1]\times[0,b_2]\mapsto\mathbb R$ be continuous for some constants $b_1,b_2>0$,
	with $F_2'$ and $F_2''$ also continuous. Suppose that, as $s\to0^+$,
	\begin{align}\label{cond1}
		F(s,s)
		&=\delta_0s^{2p+2}+\OO(s^{2p+4}),\quad
		F_2'(s,s)
		=-\delta_1s+\OO(s^3),
	\end{align}
	where $\delta_0\in\mathbb R$ and $\delta_1>0$.
	Then there exist constants $C,s_0>0$ such that
	for any $s\in(0,s_0]$, the equation $F(s,s_h)=0$
	admits a unique solution $s_h\in[s-Cs^{2p+1},s+Cs^{2p+1}]$, satisfying
	\begin{align}\label{eq:implicit-est}
		s_h-s
		=\frac{\delta_0}{\delta_1}s^{2p+1}
		+\OO(s^{2p+3}).
	\end{align}
\end{lemma}

\begin{proof}
	Since $F_2''$ is bounded near $(0,0)$, Taylor's expansion yields
	\begin{align}\label{F taylor}
		F(s,s+d)
		=F(s,s)+F_2'(s,s)d+\OO(d^2)
	\end{align}
	for sufficiently small $s$ and $d$. Taking $C>\frac{|\delta_0|}{\delta_1}$, by \eqref{cond1} and  $4p+2\ge2p+4$, we obtain
	\begin{align*}
		F(s,s+ Cs^{2p+1})
		=(\delta_0 - C\delta_1)s^{2p+2}
		+\OO(s^{2p+4})<0,\\
		F(s,s- Cs^{2p+1})
		=(\delta_0 + C\delta_1)s^{2p+2}
		+\OO(s^{2p+4})>0,
	\end{align*}
	for sufficiently small $s>0$. By continuity, there exists $s_h\in(s-Cs^{2p+1},s+Cs^{2p+1})$ such that $F(s,s_h)=0$. Moreover, for
	$y$ satisfying $|y-s|\le Cs^{2p+1}$, we have
	\[
	F_2'(s,y)
	=F_2'(s,s)+\OO(|y-s|)
	=-\delta_1s+\OO(s^3)<0
	\]
	for sufficiently small $s$. Hence the solution $s_h$ is unique in this interval.
	
	Furthermore, \eqref{F taylor} and $4p+2\ge2p+4$ gives
	\begin{align*}
		0=F(s,s_h)
		&=F(s,s)+F_2'(s,s)(s_h-s)+\OO((s_h-s)^2)\\
		&=\delta_0s^{2p+2}-\delta_1s(s_h-s)+\OO(s^{2p+4}).
	\end{align*}
	Dividing by $\delta_1s$ yields \eqref{eq:implicit-est}, which completes the proof.
\end{proof}

With the help of the above lemmas, we are now in a position to introduce the main result of this section.

\begin{theorem}\label{main}
	  Let $\la$ be an eigenvalue of the one-dimensional eigenvalue problem \eqref{laplace} and $\la_h$ be the corresponding discrete eigenvalue of CIP-FEM \eqref{VP-CIP}. Under the cnditions of Lemma~\ref{lem:properties of eig}, there exists a constant $C_0>0$ such that if $\frac{\sqrt{\la}h}{p}\le C_0$, the following error estimate for the eigenvalue holds,
	\begin{align*}
		\frac{\la_h-\la}{\la} =\Big( \frac{1}{(2p+1)}\left[\frac{p!}{(2p)!}\right]^2+\gamma\Big) \la^{p}h^{2p}+\OO(\la^{p+1}h^{2p+2}).
	\end{align*}
\end{theorem}
\begin{proof}
	Let $\tilde t=\frac tp$, $\tilde t_h=\frac {t_h}{p}$, and $\tilde{\F}(\tilde t,\tilde t_h,\ga):= \F(t,t_h,\gamma):=\det(\mathbf{D}^{\mathrm{loc}}(t,t_h)).$
	Notice that
	\begin{align}\label{Ftt}
		\tilde{\F}(\tilde t,\tilde t_h,\ga)=\det(\mathbf{D}^{\mathrm{loc}}(t,t_h))=\det(Q^{t}\,\mathbf{D}^{\mathrm{loc}}(t,t_h)\,  (Q^{t})^H)=\det(\tilde{\mathbf{D}}^{\mathrm{loc}}(t,t_h)).
	\end{align}
	
	For any square matrix $\mathbf{C}$, let $\mathbf{C}_{i,j}^*$ denotes the  cofactor of the $(i,j)^{\rm{th}}$ entry of $\mathbf{C}$, $\tilde{\mathbf{D}}_0$ be the submatrix of $\tilde{\mathbf{D}}^{\mathrm{loc}}(t,t_h)$ obtained by removing the first row and column of it.
	By the Laplace expansion of the determinant, we have
	\begin{align*}
		\tilde{\F}(\tilde t,\tilde t_h,\ga)&=\tilde{\mathbf{D}}_{1,1}^{\mathrm{loc}}(t,t_h)\big(\tilde{\mathbf{D}}_{1,1}^{\mathrm{loc}}(t,t_h)\big)^*+\sum_{j=1}^{p-1}\tilde{\mathbf{D}}_{1,j+1}^{\mathrm{loc}}(t,t_h)\big(\tilde{\mathbf{D}}_{1,j+1}^{\mathrm{loc}}(t,t_h)\big)^*\\
		&=\tilde{\mathbf{D}}_{1,1}^{\mathrm{loc}}(t,t_h) \big(\tilde{\mathbf{D}}_{1,1}^{\mathrm{loc}}(t,t_h)\big)^*-\sum_{i,j=1}^{p-1}\tilde{\mathbf{D}}_{1,j+1}^{\mathrm{loc}}(t,t_h)\tilde{\mathbf{D}}_{i+1,1}^{\mathrm{loc}}(t,t_h)\big(\tilde{\mathbf{D}}_0\big)_{i,j}^*,
	\end{align*}
	by the chain rule for derivative,
	\begin{align*}
		&\tilde{\F}_2'(\tilde t,\tilde t_h,\gamma)=\F_2'(t,t_h,\gamma)\frac{\partial t_h}{\partial \tilde t_h}\\
		=\,&p\Bigg(\frac{\partial \tilde{\mathbf{D}}_{1,1}^{\mathrm{loc}}(t,t_h)}{\partial t_h}\big(\tilde{\mathbf{D}}_{1,1}^{\mathrm{loc}}(t,t_h)\big)^*+\tilde{\mathbf{D}}_{1,1}^{\mathrm{loc}}(t,t_h)\frac{\partial \big(\tilde{\mathbf{D}}_{1,1}^{\mathrm{loc}}(t,t_h)\big)^*}{\partial t_h}\\
		&-\sum_{i,j=1}^{p-1}\bigg(\frac{\partial \tilde{\mathbf{D}}_{1,j+1}^{\mathrm{loc}}(t,t_h)}{\partial t_h}\tilde{\mathbf{D}}_{i+1,1}^{\mathrm{loc}}(t,t_h)\big(\tilde{\mathbf{D}}_0\big)_{i,j}^*+\tilde{\mathbf{D}}_{1,j+1}^{\mathrm{loc}}(t,t_h)\frac{\partial \tilde{\mathbf{D}}_{i+1,1}^{\mathrm{loc}}(t,t_h)}{\partial t_h}\big(\tilde{\mathbf{D}}_0\big)_{i,j}^*\\
		&+\tilde{\mathbf{D}}_{1,j+1}^{\mathrm{loc}}(t,t_h)\tilde{\mathbf{D}}_{i+1,1}^{\mathrm{loc}}(t,t_h)\frac{\partial \big(\tilde{\mathbf{D}}_0\big)_{i,j}^*}{\partial t_h}\bigg)\Bigg).
	\end{align*}
	Let $\mathbf{D}_0:=\big(\int_0^1 l_i'l_j'\rmd x\big)_{1\leq i,j\leq p-1}$. From \cite[Lemma 3.2]{dispersion}, we have $\alpha_0:=\det(\mathbf{D}_0)>0$. Using Lemma~\ref{tildeD} and  the definition of determinant, we derive that
	\begin{align*}
		\tilde{\F}(\tilde t,\tilde t,\gamma)=&\bigg(\Big(\frac{1}{2p+1}\left[\frac{p!}{(2p)!}\right]^2+\gamma\Big)t^{2p+2}+\OO(t^{2p+4})\bigg)\left(\alpha_0+\OO(t^2)\right)+\OO(t^{2p+4})\\
		=&\alpha_0\Big(\frac{1}{2p+1}\left[\frac{p!}{(2p)!}\right]^2+\gamma\Big)p^{2p+2}\tilde t^{\,2p+2}+\OO(\tilde t^{\,2p+4}),\\
		\tilde{\F}_2'(\tilde t,\tilde t,\gamma)=&p\big(-2t+\OO(t^{2p+1})\big)\left(\alpha_0+\OO(t^2)\right)+\OO(t^{p+3})=-2\alpha_0p^2\tilde t+\OO(\tilde{t}^3).
	\end{align*}
	Since $\mathbf A^{\rm loc}(t)$ and $\mathbf M^{\rm loc}(t)$ are smooth in $t$, and $\mathbf D^{\rm loc}(t,t_h)=\mathbf A^{\rm loc}(t)-t_h^2\mathbf M^{\rm loc}(t)$, $\tilde{\F}$ is smooth near $(0,0)$.
	Therefore, from Lemma~\ref{implicit thm}, for sufficiently small $\tilde t>0$, there exists $\tilde t_h>0$ such that $\tilde{\F}(\tilde t,\tilde t_h,\ga)=0$ and
	\begin{align*}
		\tilde t_h-\tilde t=
		\frac12 \Big( \frac{1}{2p+1} \left[\frac{p!}{(2p)!}\right]^2+\ga \Big) p^{2p}\tilde t^{\,2p+1}
		+\OO(\tilde t^{\,2p+3}).
	\end{align*}
	Since $t=\sqrt{\la}h$ and $t_h=\sqrt{\la_h}h$, we obtain
	\begin{align*}
		\sqrt{\la_h}-\sqrt{\la}=\frac ph(\tilde t_h-\tilde t)=\frac{1}{2}\Big(\frac{1}{2p+1}\left[\frac{p!}{(2p)!}\right]^2+\gamma\Big)\sqrt{\la}^{2p+1}h^{2p}+\OO(\sqrt{\la}^{2p+3}h^{2p+2}).
	\end{align*}
	Hence, for sufficiently small$\frac{\sqrt{\la}h}{p}$, we have
	\begin{align*}
		\la_h-\la&=(\sqrt{\la_h}-\sqrt{\la})^2+2\sqrt{\la}(\sqrt{\la_h}-\sqrt{\la})\\
		&=\Big(\frac{1}{2p+1}\left[\frac{p!}{(2p)!}\right]^2+\gamma\Big)\la^{p+1}h^{2p}+\OO(\la^{p+2}h^{2p+2}),
	\end{align*}
	which completes the proof of the theorem.
\end{proof}
\begin{remark}
{\rm (a)} Theorem~\ref{main} indicates an appropriate choice of the penalty parameter. More precisely, choosing $\ga = -\frac{1}{(2p+1)}\left[\frac{p!}{(2p)!}\right]^2+\OO(\la h^2)$ can improve the eigenvalue approximation from $\OO(h^{2p})$ to $\OO(h^{2p+2})$. Noting that this choice of the penalty parameter satisfies the conditions of Lemma~\ref{lem:properties of eig} when $h$ is sufficiently small.

{\rm (b)} In one dimension, the explicit expression of the eigenfunction yields $C_{\la}\ls\la^{\frac{p-1}{2}}$. Since $\la_h\to\la$ as $h\to0$, it follows from Theorem~\ref{thm:CIP-FEM error estimates} that $\abs{\la-\la_h}\ls\la^{p+1}h^{2p}$ for each fixed $\la$, where the hidden constant may still depend on $\la$. Theorem~\ref{main} further gives an explicit expression of the eigenvalue error in terms of $\la$, $p$, and $\ga$.


{\rm (c)} In contrast, the convergence order for the eigenfunctions is generally not improved. For instance, for linear elements on equidistant meshes, the discrete eigenfunction is proportional to the nodal interpolant
of the corresponding exact eigenfunction
\cite{SoftFEM2021}.
\end{remark}

\section{Extension to multi-dimensions}\label{section5}
In this section, we extend Theorems~\ref{thm:local=global} and \ref{main} to higher dimensions ($d=2,3$) on Cartesian grids. We first sketch the proof in two dimensions and then briefly indicate how the result generalizes to three dimensions.

%
%

We assume that $\Omega=(-1,1)^2$, the exact eigenvalues and eigenfunctions are given by
\begin{equation*}
	\lambda_{m_1,m_2}=\frac{{\pi}^2}{4}(m_1^2+m_2^2),
	\quad
	u_{m_1,m_2}(x,y)=\sin\frac{m_1\pi(x+1)}{2}\sin\frac{m_2\pi(y+1)}{2},
	\quad m_1,m_2\geq 1.
\end{equation*}
For simplicity, we suppose that $\mathcal{T}_h=\{[(i-1)h,ih]\times[(j-1)h,jh]: \, i,j\in\mathbb{Z}, \, 1-n\le i,j \le n\}$, where $h=\frac 1n$. Then the set of global nodes of the $p$-th order finite element space $V_h$ is $\mathcal{N}_h = \bigl\{ \bm{x}_{i,j} = \bigl( \tfrac{i}{np}, \tfrac{j}{np} \bigr) : i,j \in \mathbb{Z},\ -np < i,j < np \bigr\}$, noting that $\bm{x}_{i,j}$ with $|i|=np$ or $|j|=np$ are boundary nodes. For each node $\bm x_{i,j}\in\mathcal{N}_h$, we denote by $\phi_{i,j} = \phi_i\phi_j\in V_h$ the corresponding nodal basis function, where $ \phi_i $ is the one-dimensional nodal basis function associated with node $x_i$.

We continue to use the penalty terms introduced in Section~\ref{section4}. Then the corresponding generalized matrix eigenvalue problem of the CIP-FEM \eqref{VP-CIP} reads:
\begin{equation}\label{2deq:global-eig}
	\bigl(\prescript{(2)}{}{\mathbf{K}}+\prescript{(2)}{}{\mathbf{J}}\bigr) \prescript{(2)}{}{\mathbf{U}} = \prescript{(2)}{}{\lambda_h} \prescript{(2)}{}{\mathbf{M}} \prescript{(2)}{}{\mathbf{U}},
\end{equation}
where $\prescript{(2)}{}{\mathbf{K}}$, $\prescript{(2)}{}{\mathbf{J}}$, $\prescript{(2)}{}{\mathbf{M}}$, $\prescript{(2)}{}{\mathbf{U}}$ and $\prescript{(2)}{}{\lambda_h}$ denote the two-dimensional stiffness matrix, penalty matrix, mass matrix, eigenvector and eigenvalue, respectively. The following lemma establishes the connection between the two-dimensional matrices and its one-dimensional counterpart.

\begin{lemma}\label{lem:relation between 1d and 2d}
    Let $\mathbf{K}$, $\mathbf{J}$, and $\mathbf{M}$ denote the one-dimensional stiffness, penalty, and mass matrices, respectively, as defined in \eqref{1deq:global-eig}. Then the corresponding two-dimensional matrices admit the following Kronecker product representations:
	\begin{align}
		\prescript{(2)}{}{\mathbf{K}}&=\mathbf{K}\otimes\mathbf{M}+\mathbf{M}\otimes\mathbf{K},\label{K2}\\
		\prescript{(2)}{}{\mathbf{J}}&=\mathbf{J}\otimes\mathbf{M}+\mathbf{M}\otimes\mathbf{J},\label{J2}\\
		\prescript{(2)}{}{\mathbf{M}}&=\mathbf{M}\otimes\mathbf{M},\label{M2}
	\end{align}
	where $\otimes$ denotes the Kronecker product.
\end{lemma}
\begin{proof}
	For any basis functions $\phi_{i_1,j_1}$ and $\phi_{i_2,j_2}$ $(-np+1\leq i_1, i_2, j_1, j_2\leq np-1)$, we obtain
	\begin{align*}
		\int_{\Omega} \nabla \phi_{i_1,j_1}\cdot\nabla \phi_{i_2,j_2}&=\int_{-1}^1\int_{-1}^1  
		\Big( \phi_{i_1}'(x)\phi_{j_1}(y)\,\phi_{i_2}'(x)\phi_{j_2}(y) 
		+\phi_{i_1}(x)\phi_{j_1}'(y)\,\phi_{i_2}(x)\phi_{j_2}'(y) 
		\Big)\,\rmd x\,\rmd y\\ 
		&= \Big(\int_{-1}^1 \phi_{i_1}'\phi_{i_2}'\,\rmd x\Big)
		\Big(\int_{-1}^1 \phi_{j_1}\phi_{j_2}\,\rmd y\Big)
		+ \Big(\int_{-1}^1 \phi_{i_1}\phi_{i_2}\,\rmd x\Big)
		\Big(\int_{-1}^1 \phi_{j_1}'\phi_{j_2}'\,\rmd y\Big).
	\end{align*}
	Combining the definitions of $\mathbf{K}$, $\mathbf{M}$ and the properties of Kronecker product \cite{Kronecker1981}, we derive that \eqref{K2} holds.
	Similarly, the mass matrix satisfies \eqref{M2}.
	
	We next consider the penalty matrix. Let $\xi_k=kh$ ($-n\le k\le n$) and
	$I_\ell=(\xi_{\ell-1},\xi_\ell)$ ($-n+1\le\ell\le n$). The vertical interior faces are given by $e=\{\xi_k\}\times I_\ell$, where $-n+1\le k\le n-1$. Since $\left[
	\frac{\partial^p\phi_{i_1,j_1}}{\partial\mathbf n_e^p}\right]=(\pm1)^p[\phi_{i_1}^{(p)}]_{\xi_k}\phi_{j_1}(y),$ the contribution of all vertical interior faces to the two-dimensional penalty form is
	\begin{align*}
		&\gamma h^{2p-1}
		\sum_{k=-n+1}^{n-1}\sum_{\ell=-n+1}^{n}
		\int_{I_\ell}
		[\phi_{i_1}^{(p)}]_{\xi_k}
		[\phi_{i_2}^{(p)}]_{\xi_k}
		\phi_{j_1}(y)\phi_{j_2}(y)\,\rmd y\\
		&=
		\Big(
		\gamma h^{2p-1}
		\sum_{k=-n+1}^{n-1}
		[\phi_{i_1}^{(p)}]_{\xi_k}
		[\phi_{i_2}^{(p)}]_{\xi_k}
		\Big)
		\Big(
		\int_{-1}^1\phi_{j_1}\phi_{j_2}\,\rmd y
		\Big)\\
		&=J_1(\phi_{i_1},\phi_{i_2})
		(\phi_{j_1},\phi_{j_2}).
	\end{align*}
	Similarly, for even $p$, the contribution of all vertical boundary faces is
	\begin{align*}
		&2\gamma h^{2p-1}
		\sum_{\xi=\pm1}\sum_{\ell=-n+1}^{n}
		\int_{I_\ell}
		\phi_{i_1}^{(p)}(\xi)
		\phi_{i_2}^{(p)}(\xi)
		\phi_{j_1}(y)\phi_{j_2}(y)\,\rmd y\\
		&=
		\Big(
		2\gamma h^{2p-1}
		\sum_{\xi=\pm1}
		\phi_{i_1}^{(p)}(\xi)
		\phi_{i_2}^{(p)}(\xi)
		\Big)
		\Big(
		\int_{-1}^1\phi_{j_1}\phi_{j_2}\,\rmd y
		\Big)\\
		&=J_2(\phi_{i_1},\phi_{i_2})
		(\phi_{j_1},\phi_{j_2}),
	\end{align*}
	The case of horizontal faces can be analyzed similarly. Therefore, the penalty matrix satisfies \eqref{J2}.
    This completes the proof of the lemma.
\end{proof}

Let $N=2np-1$. Denote by $\la_{1,1,h}, \cdots, \la_{N,N,h}$ the $N^2$ eigenvalues to \eqref{2deq:global-eig}, and by $u_{1,1,h},\cdots,u_{N,N,h}$ the corresponding eigenvectors. The following theorem establishes the connection between the two-dimensional discrete eigenpairs and its one-dimensional counterpart. The proof follows from Lemma~\ref{lem:relation between 1d and 2d}, \eqref{1deq:global-eig},  the properties of Kronecker product, together with some direct calculations, and is therefore omitted.
\begin{theorem}\label{thm:la=la+la}
	Let $\{(\la_{m,h},u_{m,h})\}_{m=1}^{N}$ be the one-dimensional CIP-FE eigenpairs to \eqref{1deq:global-eig}. Then, for any $1\le m_1,m_2\le N$, the two-dimensional CIP-FE eigenpairs to \eqref{2deq:global-eig} have the following expressions:
	\begin{align*}
		\la_{m_1,m_2,h}&=\la_{m_1,h}+\la_{m_2,h},\quad
		u_{m_1,m_2,h}=u_{m_1,h}\otimes u_{m_2,h}.
	\end{align*}
\end{theorem}

The following theorem extends Theorem~\ref{main} to the two-dimensional case, whose proof follows directly from Theorems~\ref{main} and \ref{thm:la=la+la}.

\begin{theorem}\label{2dmain}
 Let $\la_{m_1,m_2}$ be an eigenvalue of the two-dimensional eigenvalue problem \eqref{laplace} and $\la_{m_1,m_2,h}$ be the corresponding discrete eigenvalue of CIP-FEM \eqref{VP-CIP}. Under the conditions of Lemma~\ref{lem:properties of eig}, there exists a constant $C_0>0$ such that if $\frac{\sqrt{\la_{m_1}}h}{p},\frac{\sqrt{\la_{m_2}}h}{p}\le C_0$, the following error estimate for the eigenvalue holds,
	\begin{align*}
		\abs{\la_{m_1,m_2}-\la_{m_1,m_2,h}} =\bigg| \frac{1}{(2p+1)}\left[\frac{p!}{(2p)!}\right]^2
		+\gamma\bigg| (\la_{m_1}^{p+1}+\la_{m_2}^{p+1})h^{2p}+\OO\big((\la_{m_1}^{p+2}+\la_{m_2}^{p+2})h^{2p+2}\big).
	\end{align*}
\end{theorem}

\begin{remark}
	{\rm (a)} Theorem~\ref{2dmain} indicates an appropriate choice of the penalty parameter. More precisely, choosing $\ga = -\frac{1}{(2p+1)}\left[\frac{p!}{(2p)!}\right]^2+\OO(\la h^2)$ can improve the eigenvalue approximation from $\OO(h^{2p})$ to $\OO(h^{2p+2})$.
	
	{\rm (b)} Compared with Theorem~\ref{thm:CIP-FEM error estimates}, we emphasize that Theorem~\ref{2dmain} gives a more explicit dependence on the polynomial degree and penalty parameter.
	
	{\rm (c)} The results in Theorem~\ref{2dmain} could be extended to the three-dimensional case with
	\begin{align*}
		\la_{m_1,m_2,m_3,h}
		&=\la_{m_1,h}+\la_{m_2,h}+\la_{m_3,h},\\
		u_{m_1,m_2,m_3,h}
		&=u_{m_1,h}\otimes u_{m_2,h}\otimes u_{m_3,h},
	\end{align*}
where $(\la_{m,h},u_{m,h})$ and $(\la_{m_1,m_2,m_3,h},u_{m_1,m_2,m_3,h})$ denote the one-dimensional and three-dimensional CIP-FE eigenpairs, respectively. 
We omit the details.
\end{remark}

\section{Numerical results}\label{section6}
In this section, we present two numerical examples to illustrate the enhanced convergence results for the eigenvalues. Under suitable regularity assumptions, the classical convergence analyses \cite{FEMbabuska,boffi2010,FEMstrang} of the FEM for the Laplace eigenvalue problem yield the following relative eigenvalue error estimate:
\begin{align*}
	\frac{\abs{\la-\la_h^{\rm FEM}}}{\abs{\la}}\lesssim h^{2p},
\end{align*}
where $\la$ and $\la_h^{\rm FEM}$ denote the exact eigenvalue and its approximation obtained by the standard FEM, respectively. Let $\la_h$ denote the corresponding eigenvalue of the CIP-FEM defined in Section~\ref{section4}. With an appropriate choice of $\ga = \ga_p+\OO(\la h^2)$ where $\ga_p=-\frac{1}{(2p+1)}\big[\frac{p!}{(2p)!}\big]^2$, Theorems~\ref{main} and \ref{2dmain} establish the following error estimate for the CIP-FEM:
\begin{align*}
	\frac{\abs{\la-\la_h}}{\abs{\la}}\lesssim h^{2p+2}.
\end{align*}

\begin{example}\label{eg1} 
	We consider the Laplace eigenvalue problem \eqref{laplace} on the domain $\Omega=(0,1)$:
	\begin{equation*}
		\begin{cases}
			&-u^{\prime\prime}=\la u,\quad x \in (0,1),\\
			&u(0)=u(1)=0,
		\end{cases}
	\end{equation*}
	with exact solutions $\la_j=j^2\pi^2$ and $u_j(x)=\sqrt{2}\sin(j\pi x),~j=1,2,3,\cdots$.
\end{example}

\begin{figure}[htbp]
	\centering
	\begin{tabular}{c} 
		\includegraphics[width=0.32\textwidth]{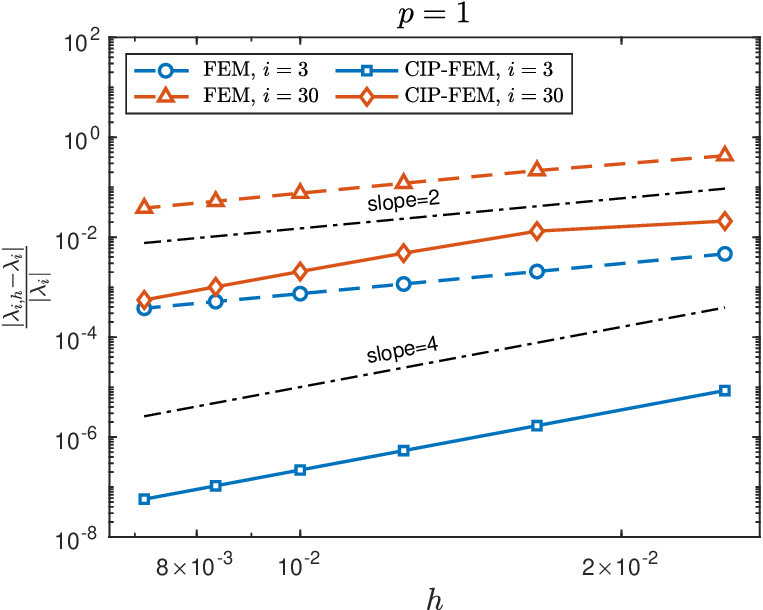}
		\includegraphics[width=0.32\textwidth]{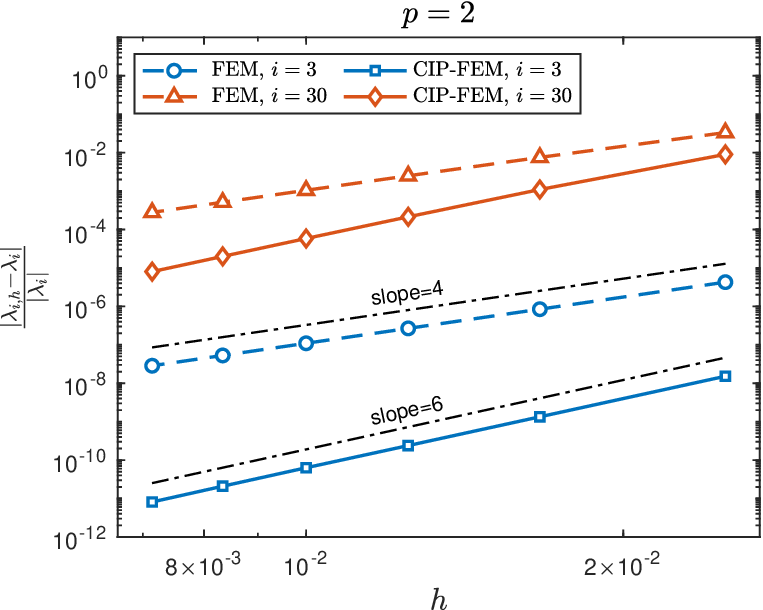} 	\includegraphics[width=0.32\textwidth]{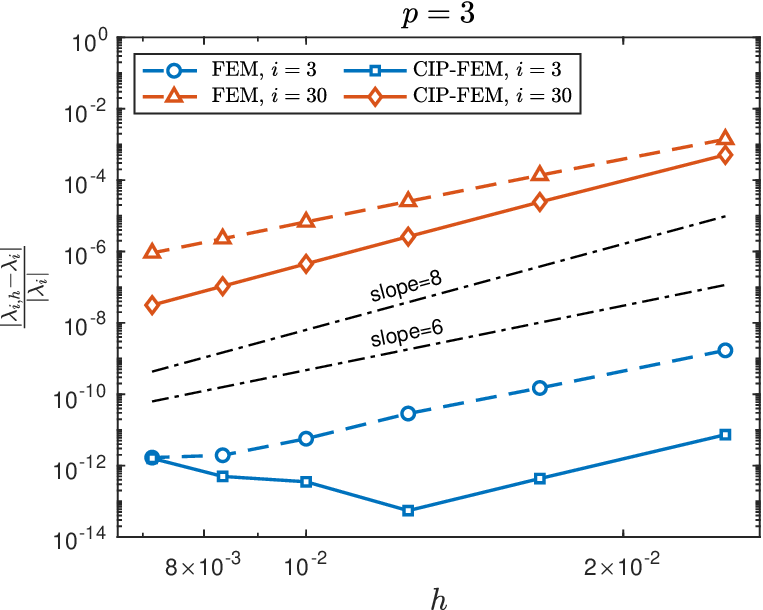}
	\end{tabular}
	\caption{Log–log plots of the relative errors of the third and thirtieth eigenvalues versus the mesh size $h$ for the FEM and CIP-FEM with polynomial degrees $p=1,2,3$ (from left to right). The dash-dotted lines indicate the reference slopes.}
	\label{fig:1d}
\end{figure}


Figure \ref{fig:1d} presents log-log plots of the relative errors of the third and thirtieth eigenvalues versus the mesh size $h$ for the standard FEM and the CIP-FEM with penalty parameter $\ga=\ga_p$ and polynomial degrees $p=1,2,3$. Note that a slope of $m$ in the error curve indicates a convergence order of $m$ with respect to $h$. For both eigenvalues, the observed convergence rates are consistent with $\OO(h^{2p})$ for the standard FEM and $\OO(h^{2p+2})$ for the CIP-FEM, demonstrating that the CIP-FEM improves the convergence order by two over the standard FEM.

We remark that, for sufficiently refined meshes, the error curves may exhibit small fluctuations in the lower-left region of the plots owing to round-off errors and the limitations of machine precision.

\begin{example}\label{eg2}
	We then consider the two-dimensional Laplace eigenvalue problem \eqref{laplace} in $\Omega = (0,1) \times (0,1)$:
	\begin{equation*}
		\left\{
		\begin{aligned}
			-\Delta u &= \lambda u, && \text{in } \Omega, \\
			u &= 0, && \text{on } \partial \Omega,
		\end{aligned}
		\right.
	\end{equation*}
	with exact solutions $\la_{i,j}=(i^2+j^2)\pi^2$ and $u_{i,j}(x,y)=2\sin(i\pi x)\sin(j\pi y),~i,j=1,2,3,\cdots$.
\end{example}

\begin{figure}[htbp]
	\centering
	\begin{tabular}{c} 
		\includegraphics[width=0.32\textwidth]{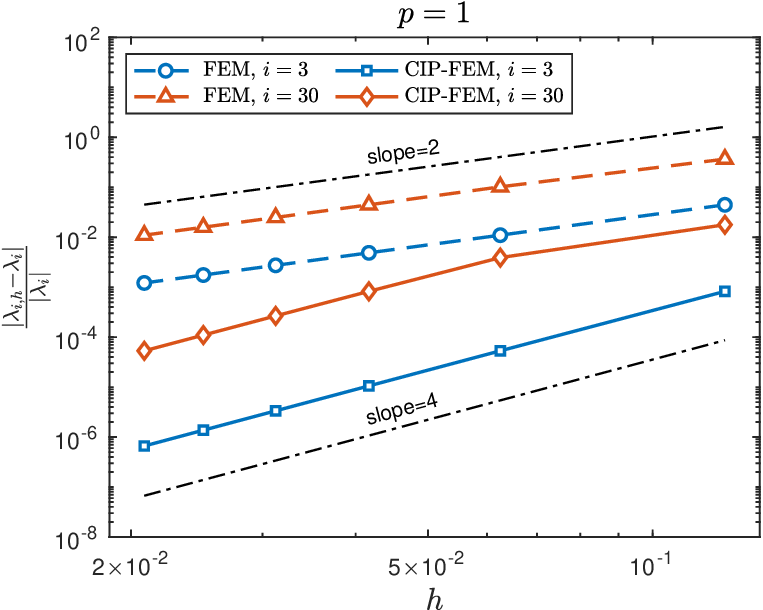}
		\includegraphics[width=0.32\textwidth]{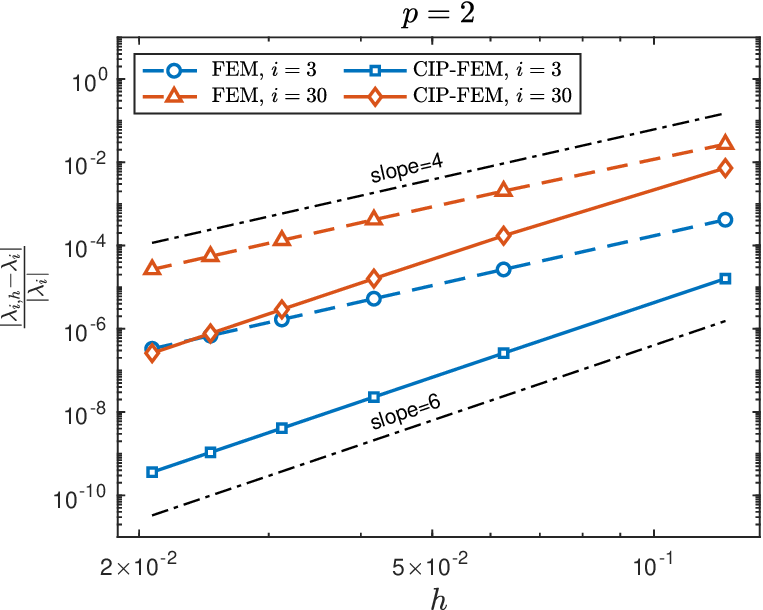} 	\includegraphics[width=0.32\textwidth]{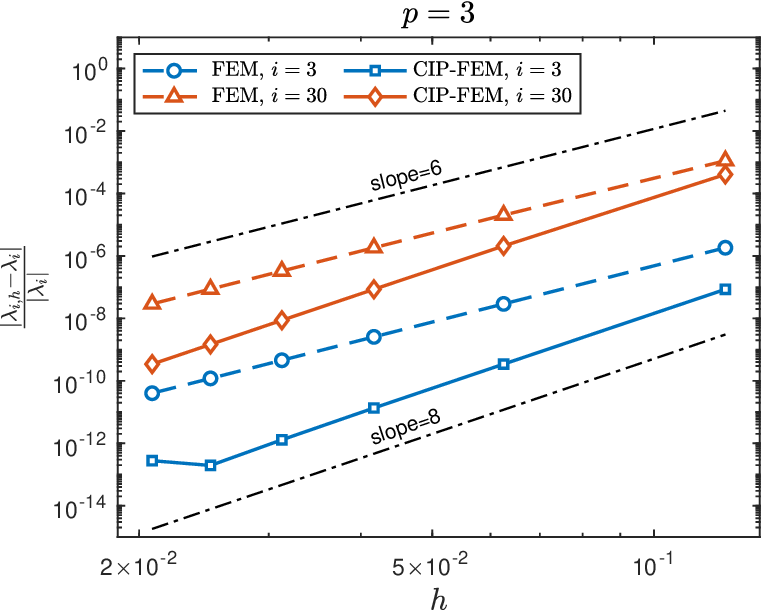}
	\end{tabular}
	\caption{Log–log plots of the relative errors of the third and thirtieth eigenvalues versus the mesh size $h$ for the FEM and CIP-FEM with polynomial degrees $p=1,2,3$ (from left to right). The dash-dotted lines indicate the reference slopes.}
	\label{fig:2d}
\end{figure}


Similar to Example~\ref{eg1}, Figure~\ref{fig:2d} shows log-log plots of the relative errors of the third and thirtieth eigenvalues versus the mesh size $h$ for the standard FEM and the CIP-FEM. We observe that the standard FEM achieves the convergence rate of $\OO(h^{2p})$, while the CIP-FEM with $\ga=\ga_p$ achieve the convergence rate of $\OO(h^{2p+2})$, which is consistent with the theoretical results.

\appendix
\section{}
\subsection{Proof of Lemma~\ref{lem:properties of eig}}\label{appendix:properties of eig}
To prepare for the proof, we first introduce some notation and establish some auxiliary lemmas. First, we decompose $\mathbf{A}^{\mathrm{loc}}$ (see Lemma~\ref{lem:1d local problem}) as $\mathbf{A}^{\mathrm{loc}}:=\mathbf{K}^{\mathrm{loc}}+\ga\mathbf{J}^{\mathrm{loc}}$ with $\mathbf{K}^{\mathrm{loc}}$ and $\mathbf{J}^{\mathrm{loc}}$ independent of $\ga$. Moreover, for $t\in\mathbb R$, define the following space
\begin{equation*}
	V_h^t:=\{v_h\in\mathcal P_p(0,1;\mathbb C):v_h(1)=e^{\bfi t}v_h(0)\}.
\end{equation*}
A basis of $V_h^t$ is given by
\begin{equation}\label{psi}
	\psi_0=l_0+e^{\bfi t}l_p,\quad \psi_j=l_j, \quad j=1,\cdots,p-1.
\end{equation}
With respect to this basis, some simple calculations show that $\psi_0^{(p)}=p^p((-1)^p+e^{\bfi t})$ and $\psi_j^{(p)}=(-1)^{p-j}\binom{p}{j}p^p$ for $1\leq j\leq p-1$ and we have,  for $0\leq i,j\leq p-1$,
  \begin{align*}
  	\mathbf{K}^{\loc}_{i+1,j+1}(t)
  	=\int_0^1\psi_j'\overline{\psi_i'}\rmd x,\quad
  	\mathbf{M}^{\loc}_{i+1,j+1}(t)
  	=\int_0^1\psi_j\overline{\psi_i}\rmd x,\quad
  	\mathbf{J}^{\loc}_{i+1,j+1}(t)
  	=2(1-\cos t)\psi_j^{(p)}
  	\overline{\psi_i^{(p)}}.
  \end{align*} 
Therefore, \eqref{1deq:local-eig} is equivalent to the following variational problem: find $0\neq u_h\in V_h^t$ and $\la_h^\loc\in\mathbb{R}$ such that
\begin{equation}\label{VP-bloch}
	\int_0^1 u_h'\overline{v_h'}\rmd x + 2\ga(1-\cos t)u_h^{(p)}
	\overline{v_h^{(p)}} = \la_h^\loc h^2\int_0^1 u_h\overline{v_h}\rmd x \quad \forall v_h\in V_h^t.
\end{equation}


The following lemma provides an identity that will be used in Lemma~\ref{lem:bp}.
\begin{lemma}\label{lem:identity}
	Let $A_{\hat{\la}}(u,v):=\int_0^1u'\overline{v'}\rmd x - \hat{\la}h^2\int_0^1u\overline{v}\rmd x,\hat{\la}\geq0$. If $u\in\mathcal P_p(0,1;\mathbb{C})$ satisfies $u(0)=0$, then the following identity holds:
	\begin{equation*}
		\mathrm{Re}A_{\hat{\la}}(u,(1-x)u')=-\frac{1}{2}\norm{u'}_{(0,1)}^2-\frac{\hat{\la}h^2}{2}\norm{u}_{(0,1)}^2-\frac{1}{2}\abs{u'(0)}^2.
	\end{equation*}
\end{lemma}
\begin{proof}
	Direct verification shows that
	\begin{align*}
	\big((1-x)|u|^2\big)'=-|u|^2+2\mathrm{Re}\big(u\overline{(1-x)u'}\big),\quad
	\big((1-x)|u'|^2\big)'=|u'|^2+2\mathrm{Re}\big(u'\big(\overline{(1-x)u'}\big)'\big).
	\end{align*}
	Integrating the above identities and using $u(0)=0$ completes the proof of the lemma.
\end{proof}

We introduce the following matrices:
\begin{align*}
	&S :=
	\begin{pmatrix}
		1 & 0 \\
		0 & I_{p-1} \\
		e^{\bfi t} & 0 
	\end{pmatrix},
	\quad\quad\quad\quad
	\hat{K}:=\left(\int_0^1 l_i'l_j'\rmd x\right)_{0\leq i,j\leq p}, \\
	&\hat{M}:=\left(\int_0^1 l_il_j\rmd x\right)_{0\leq i,j\leq p},
	\quad
	\hat{J}:=\left(l_i^{(p)}l_j^{(p)}\right)_{0\leq i,j\leq p}.
\end{align*}
It is clear that $\mathbf{A}^{\mathrm{loc}}(t)=S^H(\hat{K}+2\ga(1-\cos t)\hat{J})S$ and $\mathbf{M}^{\mathrm{loc}}(t)=S^H\hat{M}S$, where $S^H$ denotes the conjugate transpose of $S$. For $\hat{\la}\geq 0$, let
\begin{equation*}
	\hat{A}(\hat{\la}):=\hat{K}-\hat{\la}h^2\hat{M},
\end{equation*}
and define the index sets $I_-$ and $I_+$ by
\begin{equation*}
	I_-:=\{1,\cdots,p\}, \quad I_+:=\{2,\cdots,p+1\}.
\end{equation*}
In particular, for $\tau_1,\tau_2\in\{+,-\}$, we denote $\hat{A}[I_{\tau_1},I_{\tau_2}]$ the submatrix of $\hat{A}$ with row indices in $I_{\tau_1}$ and column indices in $I_{\tau_2}$. Let
\begin{align}\label{apbp}
	a_p(\hat{\la}):=\det\hat{A}(\hat{\la})[I_-,I_-], \quad
	b_p(\hat{\la}):=(-1)^p\det\hat{A}(\hat{\la})[I_-,I_+].
\end{align}
The following lemma establishes that $b_p(\hat{\la})$ is always positive, which will be used to analyze the monotonicity of the local eigenvalues.

\begin{lemma}\label{lem:bp}
	For any $\hat{\la}\geq 0$, there holds $b_p(\hat{\la})>0$.
\end{lemma}
\begin{proof}
	We first show that $b_p(\hat{\la})\neq0\;\forall \hat{\la}\geq 0$. Suppose otherwise. Since $\hat A(\hat\la)[I_-,I_+]$ is real and singular, there exists a real polynomial $0\neq u\in\mathrm{span}\{l_1,\ldots,l_p\}$ such that
	\begin{equation}\label{v}
		\int_0^1 u'v'\rmd x=\hat{\la}h^2\int_0^1 uv\rmd x \quad \forall v\in\mathrm{span}\{l_0,\cdots,l_{p-1}\}.
	\end{equation}
	Since $(1-x)u'|_{x=1}=0$, then $(1-x)u'\in\mathrm{span}\{l_0,\cdots,l_{p-1}\}$ and we may take $v=(1-x)u'$ in \eqref{v}. Lemma~\ref{lem:identity} gives that $\mathrm{Re}A_{\hat{\la}}(u,v)<0$, which is a contradiction. 
	
	Since $b_p(\hat{\la})$ is a real polynomial, the fact that $b_p(\hat{\la})\neq0$ implies that it cannot change sign on the connected interval $[0,+\infty)$. It remains to show that $b_p(0)=(-1)^p\det\hat{K}[I_-,I_+]>0$. For $x_i=\frac{i}{p}$, the Lagrange interpolation formula for the linear polynomial $1-x$ gives
	\begin{equation*}
		1-x=l_0(x)+\sum_{i=1}^{p-1}(1-x_i)l_i(x).
	\end{equation*}
	Denoting the rows of $\hat{K}[I_-,I_+]$ by $r_i$, $i=1,\cdots,p$, and performing the row operation
	\begin{equation*}
		r_1\leftarrow r_1+\sum_{i=1}^{p-1}(1-x_i)r_{i+1},
	\end{equation*}
	then the entry of the transformed first row corresponding to the $j$-th column is
	\begin{align*}
		\int_0^1\bigg(l_0'+\sum_{i=1}^{p-1}(1-x_i)l_i'\bigg)l_j'\rmd x
		=\int_0^1 l_j'(1-x)'\rmd x
		=\begin{cases}
			0, & 1\le j\le p-1,\\
			-1, & j=p.
		\end{cases}
	\end{align*}
	Hence, after the row operation, $\hat{K}[I_-,I_+]$ has the following block form:
	\begin{align*}
		\widetilde {K}:=
		\begin{pmatrix}
			\bm{0} & -1\\
			\hat{K}[I,I] & \hat{K}[I,p+1]
		\end{pmatrix},
		\quad I=\{2,\cdots,p\}.
	\end{align*}
	Therefore, we have
	\begin{equation*}
		\det(\hat{K}[I_-,I_+])=\det(\widetilde {K})=(-1)^p\det(\hat{K}[I,I]).
	\end{equation*}
	Since $\hat{K}[I,I]$ is positive definite \cite[Lemma 3.2]{dispersion}, we obtain
$b_p(0)=(-1)^p\det(\hat{K}[I_-,I_+])>0.$
	This completes the proof of the lemma.
\end{proof}

We are now in a position to prove Lemma~\ref{lem:properties of eig}.
\begin{proof}
	We divide the argument into three steps.
	
	{\it Step 1. Reality and nonnegativity of the eigenvalues.}
	For any $\bm v=(v_0,\cdots,v_{p-1})^T\in\mathbb{C}^p$, let $v=\sum_{i=0}^{p-1}v_i\psi_i\in V_h^t$.
	By the inverse inequality, we have
	\begin{equation*}
		\bm v^H\mathbf{A}^{\mathrm{loc}}(t)\bm v=\|v'\|^2_{(0,1)}+2\ga (1-\cos t)\|v^{(p)}\|_{(0,1)}^2
		\ge (1+C\min\{\ga,0\})\|v'\|^2_{(0,1)}
	\end{equation*}
	Thus, by taking $-\ga_a\le\ga\ls 1$ with $\ga_a>0$ to be sufficiently small, we conclude that $\mathbf{A}^{\mathrm{loc}}(t)$ is Hermitian positive semidefinite. Since $\mathbf M^{\mathrm{loc}}(t)$ is Hermitian positive definite, all eigenvalues of \eqref{1deq:local-eig} are real and nonnegative.
	
	{\it Step 2. Simplicity of the eigenvalues.}
	For an eigenvalue $\la_h$, denote the corresponding eigenspace by $E_{\la_h}$. By Step~1, $\la_h^\loc\geq 0$. Next, we prove that $\dim E_{\la_h^\loc}=1$. We first consider the case that $0$ is an eigenvalue. Let $u_h\in E_0$. Taking $v_h=u_h$ in \eqref{VP-bloch} and using Step~1 yield $u_h'\equiv0$, and hence $0\neq u_h\equiv C$, which implies that $E_0=\mathrm{span}\{1\}$ and $\dim E_0=1$. 
	
	Next, we suppose $\la_h^\loc>0$. Introduce the following linear operators:
	\begin{equation*}
		T_\pm:\mathcal P_p\longrightarrow\mathcal P_p,
		\quad
		T_\pm q:=q'\pm\bfi\sqrt{\la_h^\loc}hq.
	\end{equation*}
	It is clear that $T_\pm$ are injective.
	For $u_h,v_h\in V_h^t$, we have
	\begin{align}\label{theidentity}
		&\int_0^1T_-u_h\overline{T_+v_h}\rmd x - \frac{2\ga(1-\cos t)}{\la_h^\loc h^2}(T_-u_h)^{(p)}\overline{(T_+v_h)^{(p)}}\notag\\
		=&\int_0^1(u_h'-\bfi\sqrt{\la_h^\loc}hu_h)(\overline{v_h'}-\bfi\sqrt{\la_h^\loc}h\overline{v_h})\rmd x +
		2\ga(1-\cos t)u_h^{(p)}\overline{v_h^{(p)}}\notag\\
		=&\int_0^1u_h'\overline{v_h'}\rmd x - \la_h^\loc h^2\int_0^1u_h\overline{v_h}\rmd x +
		2\ga(1-\cos t)u_h^{(p)}\overline{v_h^{(p)}}.
	\end{align}
	Let
	$$(f,g)_{\mathcal P_p}:=\int_0^1f\overline{g}\rmd x - \frac{2\ga(1-\cos t)}{\la_h^\loc h^2}f^{(p)}\overline{g^{(p)}},$$ which defines an inner product when $\ga\le\ga_b$ with $\ga_b>0$ to be sufficiently small.
	If $u_h\in E_{\la_h^\loc}$, by \eqref{VP-bloch} and \eqref{theidentity}, we obtain that $(T_- u_h,T_+ v_h)_{\mathcal P_p}=0\;\forall v_h\in V_h^t$ and hence
	\begin{equation}\label{TE}
		T_-E_{\la_h^\loc}\subseteq(T_+V_h^t)_{\mathcal P_p}^{\perp}.
	\end{equation}
	Since $\dim V_h^t=p$ and $T_+$ is injective, we obtain
	\begin{equation}\label{dim}
		\dim(T_+V_h^t)_{\mathcal P_p}^{\perp}=\dim\mathcal P_p-\dim(T_+V_h^t)=\dim\mathcal P_p-\dim(V_h^t)=(p+1)-p=1.
	\end{equation}
	It follows from \eqref{TE}-\eqref{dim} that $\dim(T_-E_{\la_h^\loc})\le1$. Similarly, since $T_-$ is injective, $\dim E_{\la_h^\loc}=\dim(T_-E_{\la_h^\loc})\le1$. Since $\la_h^\loc$ is an eigenvalue, we have $\dim E_{\la_h^\loc}=1$.
	
	{\it Step 3. Monotonicity of the eigenvalues.}
	Denote the characteristic polynomial by
	\begin{equation*}
		F_{p}(\hat{\la},t):=\det(\mathbf{A}^\mathrm{loc}(t)-\hat{\la}h^2\mathbf{M}^\mathrm{loc}(t)).
	\end{equation*}
Next, we derive an explicit representation of $F$  in terms of $t$.	Let $\eta:=2\gamma(1-\cos t)$, $\hat B(\hat\la,\eta):=\hat A(\hat\la)+\eta\hat J$, $a_p^\eta(\hat\la):=\det\hat B(\hat\lambda,\eta)[I_-,I_-]$, and $b_p^\eta(\hat\lambda):=(-1)^p\det\hat B(\hat\la,\eta)[I_-,I_+]$.
	Noting that $S$ is a $(p+1)\times p$ matrix, by the Cauchy--Binet formula and the symmetry of the nodal basis, we obtain 
	\begin{align*}
		F_{p}(\hat{\la},t)&=\det\big(S^H\big(\hat{A}(\hat\la)+2\ga(1-\cos t)\hat{J}\big)S\big) \\
		&=\det(\hat{B}(\hat{\la},\eta)[I_-,I_-])
		+\det(\hat{B}(\hat{\la},\eta)[I_+,I_+]) \\
		&\quad +(-1)^{p-1}e^{\bfi t}\det(\hat{B}(\hat{\la},\eta)[I_-,I_+])
		+(-1)^{p-1}e^{-\bfi t}\det(\hat{B}(\hat{\la},\eta)[I_+,I_-]) \\
		&=2a_p^\eta(\hat{\la})-2b_p^\eta(\hat{\la})\cos t.
	\end{align*}
	Let $\bm l_-:=
	(l_0^{(p)},\ldots,l_{p-1}^{(p)})^T$ and $\bm l_+:=
	(l_1^{(p)},\ldots,l_p^{(p)})^T.$ Denote by $\mathrm{adj}(A)$  the adjugate matrix of a square matrix $A$. Applying the matrix determinant lemma \cite[Corollary 4.2]{matrixdeterminantlemma}, 
	we obtain
\begin{align}\label{apeta}
a_p^\eta(\hat\la)=\det\hat B(\hat\lambda,\eta)[I_-,I_-]=\det\big(\hat A(\hat\la)[I_-,I_-]+\eta\bm l_-\bm l_-^T\big)=a_p(\hat\la)+\eta\alpha_p(\hat\lambda),
\end{align}
where $a_p(\hat\la)$ is defined in \eqref{apbp} and $\alpha_p(\hat\lambda)
		=\bm l_-^T
		\mathrm{adj}\bigl(\hat A(\hat\lambda)[I_-,I_-]\bigr)
		\bm l_-$. Similarly,
	\begin{align}\label{bpeta}
b_p^\eta(\hat\la)=b_p(\hat\la)+\eta\beta_p(\hat\la),
\end{align}
where  $b_p(\hat\la)$ is defined in \eqref{apbp} and $\beta_p(\hat\lambda)=(-1)^p\bm l_+^T\mathrm{adj}\bigl(\hat A(\hat\lambda)[I_-,I_+]\bigr)\bm l_-$. Consequently,
	\begin{align*}
		F_{p}(\hat\la,t)
		&=2a_p(\hat\la)-2b_p(\hat\la)\cos t+4\ga(1-\cos t)\big(\alpha_p(\hat\la)-\beta_p(\hat\la)\cos t\big).
	\end{align*}
	
	Finally, we analyze the monotonicity of the local eigenvalues. By Lemma~\ref{lem:bp}, differentiating with respect to $t$ and taking $|\ga|$ to be sufficiently small gives
	\begin{equation}\label{partial t F}
		\partial_tF_{p}(\hat\la,t)=2b_p(\hat\la)\sin t
		+4\ga\big(\alpha_p(\hat\la)+\beta_p(\hat\la)-2\beta_p(\hat\la)\cos t\big)\sin t>0.
	\end{equation}
	By Step 2, $\lambda_{j,h}^\loc(t)$ is simple, and hence $\partial_{\hat{\la}}F_{p}(\la_{j,h}^\loc(t),t)\neq 0, 1\leq j\leq p.$
	Since $F_{p}(\la_{j,h}^\loc(t),t)=0$, using the implicit function theorem, we obtain
	\begin{align}\label{la'}
		(\la_{j,h}^\loc)'(t)=-\frac{\partial_{t}F_{p}(\la_{j,h}^\loc(t),t)}{\partial_{\hat{\la}}F_{p}(\la_{j,h}^\loc(t),t)}.
	\end{align}
	Since $F_{p}(\hat{\la},t)=h^{2p}\det(\mathbf{M}^\mathrm{loc}(t))\prod_{j=1}^p(\la_{j,h}^\loc(t)-\hat{\la})$, we have
	\begin{equation}\label{Fla}
		\partial_{\hat{\la}}F_{p}(\la_{j,h}^\loc(t),t)=-h^{2p}\det(\mathbf{M}^\mathrm{loc}(t))\prod_{i\neq j}(\la_{i,h}^\loc(t)-\la_{j,h}^\loc(t)).
	\end{equation}
	Therefore, it follows from \eqref{partial t F}-\eqref{Fla} that
	\begin{equation*}
		(-1)^{j+1}(\la_{j,h}^\loc)'(t)=\frac{	\partial_tF_{p}(\la_{j,h}^\loc(t),t)}{\abs{\partial_{\hat{\la}}F_{p}(\la_{j,h}^\loc(t),t)}}>0, \quad 0<t<\pi, \quad 1\leq j\leq p.
	\end{equation*}
	This completes the proof of Lemma~\ref{lem:properties of eig}.
\end{proof}

\subsection{Proof of Lemma~\ref{lem:properties of eigenvector}}\label{appendix:properties of eigenvector}
\begin{proof}
	The case $p=1$ follows immediately from $R_1=(-1)$. Suppose that $p\geq 2$. We first prove \eqref{eq:properties of eigenvector 1}. 
	For $1\leq j\leq p$, let $
	u_{j,h}^{\mathrm{loc}}=\sum_{r=0}^{p-1}\tilde U_r\psi_r$ be the eigenfunction of \eqref{VP-bloch} corresponding to the local eigenvalue $\la_{j,h}^{\loc}(t)$.
	Noting that $v_h(1)=e^{\bfi t}v_h(0)$ for any $v_h\in V_h^t$, we have $\overline{v_h(1-x)}\in V_h^t$.
	Using a change of variables and $(\overline{v_h(1-x)})^{(p)}=(-1)^p\overline{v_h^{(p)}(1-x)}$, we obtain that \eqref{VP-bloch} still holds with $u_h$ and $v_h$ replaced by $\overline{u_{j,h}^{\mathrm{loc}}(1-x)}$ and $\overline{v_h(1-x)}$, respectively. Thus
	$\overline{u_{j,h}^{\mathrm{loc}}(1-x)}$ is also an eigenfunction corresponding to $\la_{j,h}^{\loc}(t)$. By Lemma~\ref{lem:properties of eig}, $\la_{j,h}^{\loc}(t)$ is simple, and hence $\overline{u_{j,h}^{\mathrm{loc}}(1-x)}=Cu_{j,h}^{\mathrm{loc}}(x)$ for some constant $C\in\mathbb C$. Taking $x=0$ and $x=r/p,\;1\le r\le p-1$, respectively, we obtain
	\begin{align*}
		e^{-\bfi t}\overline{\tilde U_0}=C\tilde U_0,\qquad
		\overline{\tilde U_{p-r}}=C\tilde U_r,\qquad 1\le r\le p-1,
	\end{align*}
	which implies \eqref{eq:properties of eigenvector 1}.
	
	Next, we prove \eqref{eq:properties of eigenvector 2}--\eqref{eq:properties of eigenvector 3}. Let $t=i\pi,\;1\leq i\leq p$. Since $e^{\bfi t}=(-1)^i$, the same argument without complex conjugation gives $u_{j,h}^{\mathrm{loc}}(1-x)=\sigma_j(\gamma)u_{j,h}^{\mathrm{loc}}(x)$, where $\sigma_j(\ga)$ is constant in $x$. Then we have $
		u_{j,h}^{\mathrm{loc}}(x)=\sigma_j(\gamma)u_{j,h}^{\mathrm{loc}}(1-x)=\sigma_j(\gamma)^2u_{j,h}^{\mathrm{loc}}(x)$, 
	which implies $\sigma_j^2(\gamma)=1$. By \eqref{psi}, the coefficient vector of $u_{j,h}^{\mathrm{loc}}(1-x)$ is $R_i\mathbf U_{j,h}^{\loc}(i\pi)$, and hence
	\begin{align}\label{eq:RU}
		R_i\mathbf U_{j,h}^{\loc}(i\pi)=\sigma_j(\gamma)\mathbf U_{j,h}^{\mathrm{loc}}(i\pi), \qquad \sigma_j(\gamma)\in\{-1,1\}.
	\end{align}
	By the simplicity of the eigenvalues, we may choose $u_{j,h}^{\mathrm{loc}}$ to depend continuously on $\ga$ near any point of $[-\ga_a,\ga_b]$ (see \cite[Theorem~2]{GreenbaumLiOverton2020}).
	Hence $\sigma_j(\ga)$ is continuous and must be constant on this interval.
	
	It remains to determine $\sigma_j(0)$. Suppose $\ga=0$. For any $0\neq v_h\in V_h^t$, let
	$
	\mathcal R(v_h):=
	\frac{\|v_h'\|_{(0,1)}^2}{\norm{v_h}_{(0,1)}^2}
	$
	denote the Rayleigh quotient associated with \eqref{VP-bloch}. For $0\neq v_h, v_h'\in V_h^t$, integration by parts and the Cauchy–Schwarz inequality yield
	\begin{align*}
		\|v_h'\|_{(0,1)}^2=-\int_0^1 v_h''\overline{v_h}\,\rmd x
		\leq \|v_h''\|_{(0,1)}\|v_h\|_{(0,1)},
	\end{align*}
	which implies that
	\begin{equation}\label{rayleigh}
			\mathcal R(v_h)\leq	\mathcal R(v_h').
	\end{equation}
	
	We first consider the case where $i$ is odd. Since $v_h(1)=-v_h(0)$ for any $v_h\in V_h^t$, $V_h^t$ contains no nonzero constant functions. Noting that the eigenfunction $u_{j,h}^{\mathrm{loc}}$ satisfying  $u_{j,h}^{\mathrm{loc}}(1-x)=\pm u_{j,h}^{\mathrm{loc}}(x)$ is either symmetric or antisymmetric about $x=\frac12$, we next show that the eigenvalues corresponding to the symmetric
	and antisymmetric eigenfunctions interlace.
	Let $X:=\{v_h\in V_h^t:v_h(1-x)=-v_h(x)\}$ and $Y:=\{v_h\in V_h^t:v_h(1-x)=v_h(x)\}$ be the subspace of $V_h^t$ consisting of symmetric and antisymmetric functions, respectively. Let $\alpha_k$ and $\beta_k$ be the $k$-th largest eigenvalues
	$\la_{j,h}^{\loc}(i\pi)h^2$ of \eqref{VP-bloch} restricted to
	$X$ and $Y$, respectively. Then \cite[Theorem~4.2.6]{Matrixanalysis} gives
	\begin{align}\label{min max}
		\alpha_k=\max_{\substack{S\subseteq X\\\dim S=k}}
		\min_{0\neq v_h\in S}\mathcal R(v_h),
		\qquad
		\beta_k=\max_{\substack{S\subseteq Y\\\dim S=k}}
		\min_{0\neq v_h\in S}\mathcal R(v_h).
	\end{align}
	For any subspace $S\subseteq Y$ with $\dim S=k$, let $S':=\{v_h':v_h\in S\}$. It is clear that $S'\subseteq X$ and $\dim S'=\dim S=k$. Therefore, it
	follows from \eqref{rayleigh} and \eqref{min max} that
	\begin{align*}
		\alpha_k
		&\geq \min_{0\neq w_h\in S'}\mathcal R(w_h)
		= \min_{0\neq v_h\in S}\mathcal R(v_h')
		\geq \min_{0\neq v_h\in S}\mathcal R(v_h),
	\end{align*}
	which yields $\alpha_k\geq\beta_k$.
	Next, we show that $\beta_k\geq\alpha_{k+1}$. For any subspace $S\subseteq X$ with $\dim S=k+1$, noting that
	$v_h'(1-x)=v_h'(x)$ for any $v_h\in S$, we need only impose $v_h'(0)=0$ to ensure $v_h'\in V_h^t$ and $v_h'\in Y$. Clearly, $\dim\{v_h\in S:v_h'(0)=0\}\geq k$. We may choose a $k$-dimensional subspace $S_0\subseteq S$
	such that $v_h'(0)=0$ for all $v_h\in S_0$. By the same argument
	as above, we obtain
	\begin{align*}
		\beta_k
		&\geq \min_{0\neq v_h\in S_0}\mathcal R(v_h')
		\geq \min_{0\neq v_h\in S_0}\mathcal R(v_h)
		\geq \min_{0\neq v_h\in S}\mathcal R(v_h),
	\end{align*}
	which implies $\beta_k\geq\alpha_{k+1}$.
Therefore, by Lemma~\ref{lem:properties of eig}, we have
	$$
		\alpha_1=\la_{p,h}^{\loc}(i\pi)h^2>\beta_1=\la_{p-1,h}^{\loc}(i\pi)h^2>\alpha_2=\la_{p-2,h}^{\loc}(i\pi)h^2>\beta_2=\la_{p-3,h}^{\loc}(i\pi)h^2>\cdots,$$
	which gives that the corresponding eigenfunctions $u_{p-j,h}^{\mathrm{loc}}$ is symmetric if $j$ is odd and antisymmetric if $j$ is even. Therefore, 
 $\sigma_{p-j}(0)=(-1)^{j+1},\;0\leq j\leq p-1$. Taking $j=p-i$ and $j=p-i-1$, respectively, and noting
	that $\sigma_j(\ga)=\sigma_j(0)$, we have
	\begin{align*}
	\sigma_i(\ga)&=(-1)^p \quad\text{and}\quad
		\sigma_{i+1}(\ga)=(-1)^{p+1}, \quad \text{for odd $i$,}
	\end{align*}
	which together with \eqref{eq:RU} implies that \eqref{eq:properties of eigenvector 2}--\eqref{eq:properties of eigenvector 3} hold for odd $i$.
	
	For even $i$, a similar argument gives $\sigma_{p-j}(0)=(-1)^{j},\;0\leq j\leq p-1$, and therefore, \eqref{eq:properties of eigenvector 2}--\eqref{eq:properties of eigenvector 3} hold for even $i$. We omit the details.
This completes the proof of the lemma.
\end{proof}

\bibliographystyle{plain} 
\bibliography{references}

\end{document}